\documentclass[11pt]{amsart}

\usepackage{a4wide}
\usepackage[english]{babel}
\usepackage[sort,nospace,compress,noadjust]{cite}

\usepackage{amssymb,mathtools,mathrsfs}
\usepackage{enumitem,xspace}

\usepackage{graphicx,tikz,tikz-cd,tkz-graph}
\usetikzlibrary{trees,positioning}

\usepackage{listings,subcaption}
\usepackage[hidelinks]{hyperref}

\tikzset{
    end/.style={circle,minimum width=4pt,fill,inner sep=0pt}
}

\numberwithin{equation}{section}

\theoremstyle{plain}
\newtheorem{THM}{Theorem}[section]
\newtheorem{PROP}[THM]{Proposition}
\newtheorem{COR}[THM]{Corollary}
\newtheorem{CLM}{Claim}[THM]

\newenvironment{claimproof}[1][\proofname]
    {\begin{proof}[#1 of Claim~\theCLM]}
    {\end{proof}}

\theoremstyle{definition}
\newtheorem{EX}[THM]{Example}
\newtheorem{OBS}[THM]{Observation}

\theoremstyle{remark}
\newtheorem*{REM}{Remark}

\renewcommand{\leq}{\leqslant}
\renewcommand{\geq}{\geqslant}

\newcommand{\dotcup}{\mathbin{\dot\cup}}
\newcommand{\embedsto}{\hookrightarrow}
\newcommand{\NN}{\mathbb{N}}

\DeclareMathOperator{\Age}{Age}
\DeclareMathOperator{\ar}{ar}
\DeclareMathOperator{\im}{im}

\newcommand{\C}{\mathscr{C}}
\newcommand{\F}{\mathscr{F}}

\newcommand{\calA}{\mathcal{A}}
\newcommand{\calF}{\mathcal{F}}
\newcommand{\calO}{\mathcal{O}}

\newcommand{\bA}{\mathbf{A}}
\newcommand{\bB}{\mathbf{B}}
\newcommand{\bC}{\mathbf{C}}
\newcommand{\bD}{\mathbf{D}}
\newcommand{\bF}{\mathbf{F}}
\newcommand{\bG}{\mathbf{G}}
\newcommand{\bH}{\mathbf{H}}
\newcommand{\bT}{\mathbf{T}}
\newcommand{\bU}{\mathbf{U}}
\newcommand{\bX}{\mathbf{X}}

\newcommand{\AP}{\ensuremath{\mathrm{AP}}\xspace}
\newcommand{\ie}{i.e.\@\xspace}

\newcommand{\Erdos}{Erd\H{o}s\xspace}
\newcommand{\Renyi}{R\'enyi\xspace}

\author[A.\,Kwiatkowska]{Aleksandra Kwiatkowska}
\address[A.\,Kwiatkowska]{Instytut Matematyczny, Uniwersytet Wroc{\l}awski,  pl. Grunwaldzki 2/4, 50-384 Wroc{\l}aw, Poland {\bf{and}} Institut f\"{u}r Mathematische Logik und Grundlagenforschung, Universit\"{a}t  M\"{u}nster,  Einsteinstrasse 62, 48149  M\"{u}nster, Germany } 
\email{aleksandra.kwiatkowska@math.uni.wroc.pl; kwiatkoa@uni-muenster.de}

\author[B.\,Pavlica]{Bojana Pavlica}
\address[B.\,Pavlica]{Department of Mathematics and Informatics\\
University of Novi Sad\\21000 Novi Sad\\Serbia} 
\email{bojana@dmi.uns.ac.rs}

\title{Probabilistic construction of a universal binary branching tree}
\subjclass[2020]{Primary 03C15; Secondary 06A07, 60C05}
\keywords{Random relational structures, probabilistic construction,
forests, binary branching trees, amalgamation,
homomorphism-homogeneity}

\begin{document}

\begin{abstract}
    We present an explicit adaptation of the Droste--Kuske probabilistic construction to the class of all finite forests, which does not have the amalgamation property. To this end, we characterise the obstruction to amalgamation of finite forests and use this characterisation to develop an algorithm that preserves admissibility throughout the construction by means of an explicit local rule. We formulate the algorithm in pseudo-code and describe the associated probability space in terms of a decision tree. We prove that the resulting probability measure is concentrated on a single isomorphism class, that of a dense binary branching tree $\calF = (\NN, \prec, \parallel)$ without minimal or maximal elements. This tree is universal for the class of finite forests but not homogeneous. Furthermore, we show that its $\{\prec\}$-reduct is homomorphism-homogeneous, whereas $\calF$ itself is not.
\end{abstract}

\maketitle

A foundational probabilistic construction of a countably infinite relational structure appeared in the early 1960s, in a proof by \Erdos and \Renyi~\cite[Lemma 3, pp.~309--310]{ErdRen63Asymmetric}.
It follows from their proof that a countably infinite random graph, obtained by independently assigning an edge to each pair of distinct vertices with a fixed probability $p\in(0,1)$, is almost surely isomorphic to a single fixed graph. An explicit formulation of the construction can be found in \cite[pp.~351--352]{Hod93Mod} and~\cite[pp.~86~ff.]{Cam1990Oligomorphic}. A natural question is whether this probabilistic approach can be extended beyond graphs.

Droste and Kuske developed such a generalisation. In \cite[Section~3.1, p.~249]{DroKus03Random}, they introduced a probabilistic construction for classes of relational structures containing an infinite $\omega$-categorical universal homogeneous structure $\bU$, and proved that their construction produces $\bU$ almost surely. Their method enumerates tuples of elements and randomly decides whether the corresponding relation holds, subject to the constraints imposed by the class under consideration.

They first illustrate the method for partial orders. Taking $\NN$ as the underlying set, they enumerate pairs of natural numbers and successively decide whether the corresponding elements are related or incomparable, subject only to the requirement that the resulting structure remain a partial order. They prove that, under the natural enumeration~\cite[p.~244]{DroKus03Random},
the universal homogeneous poset is obtained with probability~$1$.

Unlike the  \Erdos--\Renyi construction for graphs, however, the outcome of the procedure may depend on the chosen enumeration of the two-element subsets of $\NN$. This is particularly apparent for linear orders. For example, Droste and Kuske show that a dynamic enumeration, in which the order of enumeration depends on the outcomes of earlier decisions, yields almost surely a linear order isomorphic to $\NN$, rather than to the rationals~\cite[Theorem~4]{DroKus03Random}.

The main result of Droste and Kuske on the probabilistic construction of universal homogeneous structures relies on the amalgamation property. This raises the question of whether the underlying mechanism can be adapted to a class lacking this property. We consider the class $\F$ of all finite forests. As shown in Example~\ref{ex_noAP}, $\F$ does not have the amalgamation property. Consequently, no homogeneous structure has age $\F$, and the result of Droste and Kuske~\cite[Theorem~6, p.~250]{DroKus03Random} is not directly applicable. In particular, there is no a priori candidate for the outcome of the construction. Moreover, given the sensitivity of the procedure to the choice of enumeration, it is by no means clear that the resulting probability measure should concentrate on a single isomorphism class.

Nevertheless, we show that the probabilistic approach of Droste and Kuske can be adapted to the class of finite forests and that the resulting measure does indeed concentrate on a single isomorphism class. To this end, we develop what we shall refer to as the \emph{forest construction algorithm}. Our main result (Theorem~\ref{thm:main} and Corollaries~\ref{cor:unique} and~\ref{cor:universal}) establishes that, with probability~$1$, this algorithm produces a countable \emph{dense binary branching tree without minimal or maximal elements}, which we characterise uniquely up to isomorphism. Moreover, this tree is universal for the class of finite forests, although it is not homogeneous.

Our starting point is a complete characterisation of the failure of amalgamation for finite forests, which may be of independent interest. In Theorem~\ref{thm_TreeAmalgam}, we identify a single configuration that constitutes the only obstruction to
amalgamating two finite forests over a common induced subforest. Moreover, we show that whenever such an amalgam exists, a strong amalgam also exists.

This characterisation plays a crucial role in establishing the correctness of the forest construction algorithm. In the Droste--Kuske construction, each random decision is subject to a global admissibility condition, namely the existence of a completion of the relations determined thus far to a structure in the class under consideration. For forests, we replace it by an explicit local rule. The admissible relations between an earlier node and the newly introduced one are determined by the three-element configurations they form with nodes already resolved. The key modification of the Droste--Kuske procedure consists in allowing certain forced decisions to be made ahead of the order prescribed by the natural enumeration. We show that a single forward pass at each step suffices to ensure that the relations determined thus far always admit a forest completion. 

We then formalise the algorithm in pseudo-code and describe its underlying probability space using a decision tree. We show that the probability measure induced by the local rule coincides with that determined by the global admissibility condition. Furthermore, we establish a homeomorphism between the branch space of this decision tree and that of Cameron's tree of an age, and show that this homeomorphism is not measure-preserving with respect to the two probability measures under consideration.

Finally, we investigate the properties of the random forest $\calF = (\NN, \prec, \parallel)$ produced by our algorithm and establish the main result stated above. We further show that, although its $\{\prec\}$-reduct is homomorphism-homogeneous, $\calF$ is not (Corollary~\ref{cor:reductHH} and Proposition~\ref{prop:notHH}). 

We also consider the expansion of the resulting tree by a definable ternary relation. This expansion is homogeneous and hence within the scope of the Droste--Kuske theorem (Corollary~\ref{cor:C_homogeneous}). In the remark following the proof of Corollary~\ref{cor:C_homogeneous}, we explain why this observation alone does not yield our main result. Our algorithm determines only the forest order, whereas the ternary relation on a given finite set of nodes may be determined only at a later stage of the construction. We conclude with two examples illustrating how decisions made at earlier stages affect the probabilities and admissibility of subsequent placements.

\section{Preliminaries}

We write $\NN$ for the set of positive integers and set $\omega \coloneqq  \NN \cup \{0\}$. Throughout, we use \emph{countable} to mean finite or countably infinite.

Let $\sigma$ denote a countable relational signature. A $\sigma$-\emph{structure} $\bA$ is a pair
$(A, (R^\bA)_{R \in \sigma})$, where $A$ is a set and, for each $R\in\sigma$, $R^\bA$ is a relation on $A$ of arity $\ar(R)$. 

Let $\bA$ and $\bB$ be $\sigma$-structures. A map $h\colon A\to B$ is a \emph{homomorphism} from $\bA$ to $\bB$, written $h\colon\bA\to\bB$, if, for every $n$-ary relation symbol $R\in\sigma$ and all $a_1,\dots,a_n\in A$,
\[
    (a_1,\dots,a_n)\in R^\bA \implies (h(a_1),\dots,h(a_n))\in R^\bB.
\]
A homomorphism $h\colon\bA\to\bB$ is an \emph{embedding}, written $h\colon\bA\embedsto\bB$, if it is injective and the above implication holds in both directions. A surjective embedding is an \emph{isomorphism}, in which case we write $\bA\cong\bB$ and say that $\bA$ and $\bB$ are \emph{isomorphic}. Homomorphisms and isomorphisms from a structure to itself are called \emph{endomorphisms} and \emph{automorphisms}, respectively.

A $\sigma$-structure $\bB$ is a \emph{substructure} of a  $\sigma$-structure  $\bA$, written $\bB\leq \bA$, if the inclusion map $\iota \colon \bB\to \bA$ is an embedding.  If $\sigma' \subseteq \sigma$, then the \emph{$\sigma'$-reduct} of $\bA$ is the $\sigma'$-structure $\bA\mathord{\upharpoonright}\sigma'
\coloneqq (A, (R^\bA)_{R \in \sigma'})$. For $C\subseteq A$, the substructure of $\bA$ \emph{induced} (or
\emph{generated}) \emph{by} $C$ is denoted by $\langle C\rangle_\bA$. It is
\emph{finitely generated} if it is generated by a finite set.
Since our signatures are relational, every finitely generated
structure is finite.

Let $\C$ be a class of finitely generated $\sigma$-structures. We say that $\C$ has the \emph{amalgamation property} (\AP) if, for all $\bA, \bB_1, \bB_2 \in \C$ and embeddings $f_1 \colon \bA \embedsto \bB_1$ and $f_2 \colon \bA \embedsto \bB_2$,  there
exist $\bC \in \C$ and embeddings $g_1 \colon \bB_1 \embedsto \bC$ and $g_2 \colon \bB_2 \embedsto \bC$ such that $g_1 \circ f_1 = g_2 \circ f_2$. If, in addition, $g_1(B_1)\cap g_2(B_2) = g_1(f_1(A)) = g_2(f_2(A))$, then $\bC$, together with the embeddings $g_1$ and $g_2$, is called a \emph{strong amalgam} of $\bB_1$ and $\bB_2$ over $\bA$. A $\sigma$-structure $\bU$ is \emph{universal} for $\C$ if every $\sigma$-structure in $\C$ embeds into $\bU$.

The \emph{age} of a $\sigma$-structure $\bU$, denoted by $\Age(\bU)$, is the class of all the finite $\sigma$-structures that embed into $\bU$. A class $\C$ of finite $\sigma$-structures is called an \emph{age} if $\C = \Age(\bU)$ for some countable $\sigma$-structure $\bU$.

A $\sigma$-structure $\bU$ is called \emph{homogeneous} if every isomorphism between finite substructures of $\bU$ extends to an automorphism of $\bU$, and \emph{homomorphism-homogeneous} if every homomorphism between finite substructures of $\bU$ extends to an endomorphism of $\bU$.

A \emph{partially ordered set}, or \emph{poset}, is a relational structure $(P, \leq)$ in which $\leq$ is reflexive, antisymmetric, and transitive. A \emph{strict partial order} is a relation that is irreflexive and transitive. Throughout, for a strict partial order $<$, we write $x\leq y$ if $x<y$ or $x=y$.
 
Let $(P,\leq)$ be a poset and let $<$ denote its associated strict order. Given a (possibly empty) subset $Q\subseteq P$
and an element $r\in P$, define
\begin{align*}
    \downarrow\!Q
    &\coloneqq \{p\in P\mid (\forall q\in Q)\;p<q\},
    &\qquad
    \uparrow\!Q
    &\coloneqq \{p\in P\mid (\forall q\in Q)\;q<p\},\\
    \downarrow\!r
    &\coloneqq \{p\in P\mid p<r\},
    &\qquad
    \uparrow\!r
    &\coloneqq \{p\in P\mid r<p\}.
\end{align*}

In particular, $\downarrow\!\emptyset=\uparrow\!\emptyset=P$.

A poset $(P,\leq)$ is called \emph{dense} if, for all $x,y\in P$ with $x<y$, there exists $z\in P$ such that $x<z<y$.

A \emph{forest} is a strict poset $\bF=(F,<)$ in which $\downarrow\!x$ is a chain for every $x\in F$. The elements of a forest are called \emph{nodes}. We can also view a forest as a relational structure in the expanded signature $\rho\coloneqq\{\prec,\wr\wr\}$, where $\prec$ is interpreted as the forest order $<$ and $\wr\wr$ as the corresponding irreflexive incomparability relation $\parallel$, defined by
\[
    x\parallel y \iff x\neq y \land x\nless y \land y\nless x.
\]
Accordingly, we will use the term \emph{forest} interchangeably for the poset $(F,<)$ and for its relational expansion $(F,<,\parallel)$, distinguishing between the two whenever the signature is relevant. There is no ambiguity in doing so, as the relation $\parallel$ is uniquely determined by $<$. We use $\preceq$ for the reflexive closure of $\prec$, and similarly for subscripted orders.

A forest $\bF = (F, <)$ is \emph{connected} if every pair of distinct nodes has a common lower bound, that is, for all distinct $u,v\in F$, there exists $w\in F$ such that $w\leq u$ and $w\leq v$. A connected forest is called a \emph{tree}. A tree is \emph{rooted} if it has a least element, called its \emph{root}.

Let $\bF$ be a tree and let $u,v\in F$, with $u$ an immediate predecessor of $v$. Then $u$ is called the \emph{parent} of $v$, and $v$ is called a \emph{child} of $u$. A node of a forest is called an \emph{end node} if it is maximal with respect to the forest order. A \emph{branch} of a rooted tree is a maximal linearly ordered subset extending upward from the root.

Following \cite{DroKus03Random}, we expand $\rho$ to $\rho'\coloneqq\{\prec,\bar{\prec},\wr\wr,\bar{\wr\wr}\}$, where all four symbols are binary relation symbols. 
Let $\F_{\rho'}$ be the class of all $\rho'$-structures $(F,<,\bar{<},\parallel,\bar{\parallel})$ such that $(F,<,\parallel)$ is a forest, with $\bar{<}\coloneqq F^2\setminus<$ and $\bar{\parallel}\coloneqq F^2\setminus\parallel$.

Following \cite[p.~249]{DroKus03Random}, a finite $\rho'$-structure $(F,<',\bar{<}',\parallel',\bar{\parallel}')$ is called \emph{admissible} if there exists $(F,<,\bar{<},\parallel,\bar{\parallel})\in\F_{\rho'}$ such that \[
<'\subseteq<,\qquad
\bar{<}'\subseteq\bar{<},\qquad
\parallel'\subseteq\parallel,\qquad
\bar{\parallel}'\subseteq\bar{\parallel}.
\]
We also call the $\rho$-reduct of an admissible $\rho'$-structure \emph{admissible}. Thus, a finite $\rho$-structure $(F,<',\parallel')$ is admissible, or equivalently a \emph{partial forest}, if there exists a forest $(F,<,\parallel)$ such that
\[
<'\subseteq<,\qquad \parallel'\subseteq\parallel.
\]
Any such forest $(F,<,\parallel)$ is referred to as a \emph{forest completion} of the partial forest $(F, <', \parallel')$. In what follows, we work directly with partial forests, rather than with admissible structures in the expanded signature $\rho'$.

\section{Amalgamation of Finite Forests}

The class of finite forests does not have the amalgamation property, as illustrated in Example~\ref{ex_noAP}. Somewhat surprisingly, the failure of amalgamation can be attributed to the occurrence of a single configuration, as we show in Theorem~\ref{thm_TreeAmalgam}. In doing so, we obtain a criterion for determining whether two finite forests can be amalgamated over a common induced subforest.

\begin{EX}\label{ex_noAP}
    Let $\bA=(A,<_{\bA})$, $\bB=(B,<_{\bB})$, and $\bC=(C,<_{\bC})$ be the forests with
    \[
    \begin{aligned}
    &A=\{a_1,a_2,a_3\},\quad B=\{b_1,b_2,b_3,b_4\},\quad
    C=\{c_1,c_2,c_3,c_4\},\\[-2pt]
    &<_{\bA}=\emptyset,\quad
    <_{\bB}=\{(b_4,b_1),(b_4,b_3)\},\quad
    <_{\bC}=\{(c_4,c_2),(c_4,c_3)\}.
    \end{aligned}
    \]
    Then the maps $f_1\colon\bA\to\bB \colon a_i\mapsto b_i$ and $f_2\colon\bA\to\bC \colon a_i\mapsto c_i$, where $i \in \{1,2,3\}$, are embeddings.
    
    We show that $\bB$ and $\bC$ cannot be amalgamated over $\bA$. 
    
    Suppose, for a contradiction, that there exist a forest $\bD := (D, <_\bD)$ and embeddings  $g_1\colon\bB\embedsto\bD$ and $g_2\colon\bC\embedsto\bD$ satisfying $g_1\circ f_1=g_2\circ f_2$. Set
    $x := g_1(b_4)$ and $y := g_2(c_4)$. 
    
    Since   $x<_\bD g_1(b_3)=g_2(c_3)$ and $y<_\bD g_2(c_3)$, and strict predecessors of any node in a forest form a chain, we distinguish the following two cases:
    \begin{enumerate}
        \item If $x=y$ or $y<_\bD x$, then $y<_\bD g_1(b_1)=g_2(c_1)$, contradicting the fact that $g_2$ is an embedding, since $c_4\nless_\bC c_1$.
        
        \item If $x<_\bD y$, then $x<_\bD g_2(c_2)=g_1(b_2)$, contradicting the fact that $g_1$ is an embedding,
        since $b_4\nless_\bB b_2$.
    \end{enumerate}  
    Thus $\F$ does not have the amalgamation property.

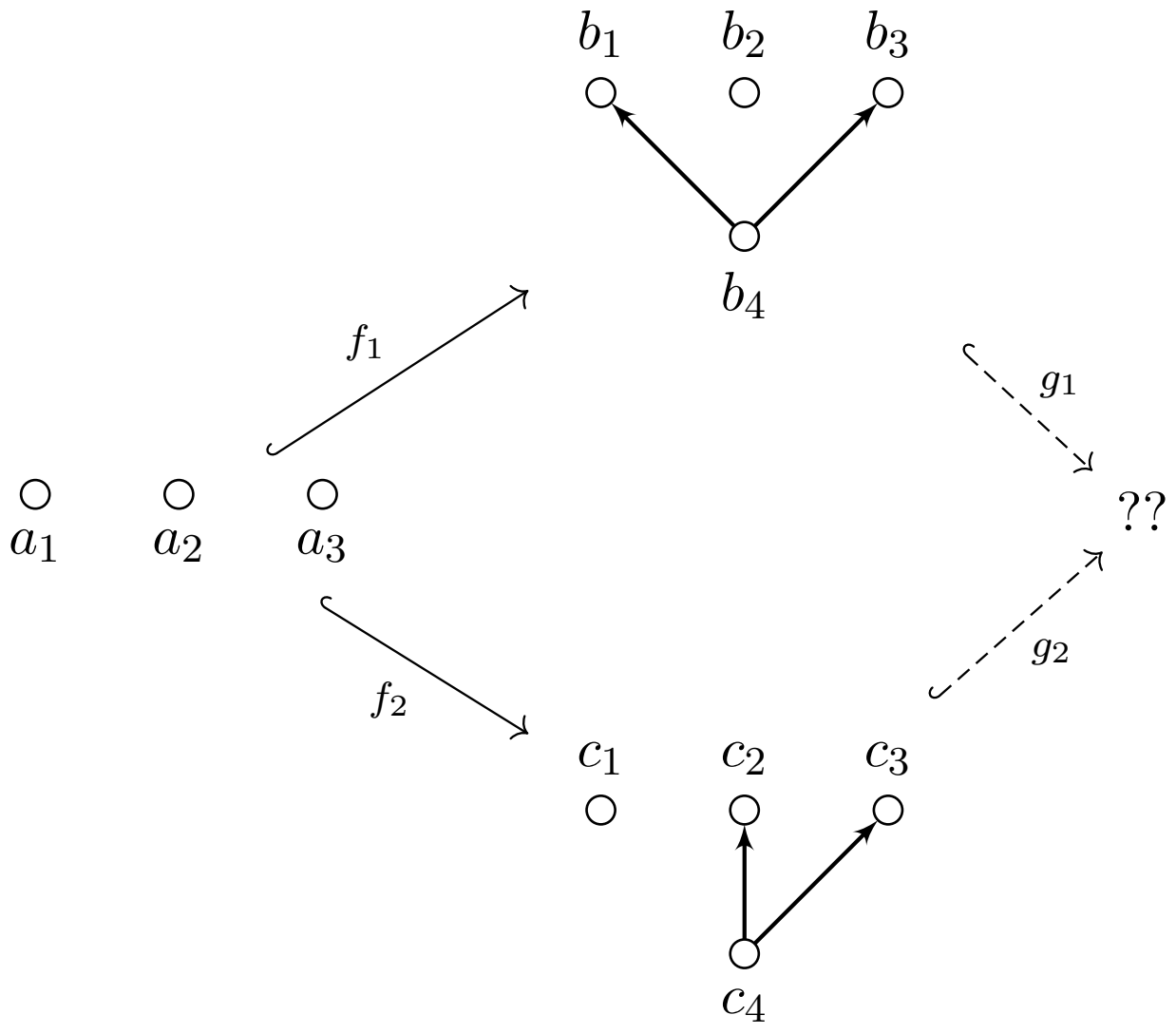
\begin{figure}[h!]
    \centering
    \begin{tikzcd}
    &\begin{tikzpicture}[baseline={(current bounding box.center)}]
              \SetGraphUnit{1}
              \GraphInit[vstyle=Welsh]
              \renewcommand*{\VertexSmallMinSize}{1pt}
              \SetVertexMath
              \SetVertexLabel
              \tikzset{EdgeStyle/.style = {->,> = latex'}}

              \Vertex[x=0,y=0, Lpos=90,L={b_1}]{a}
              \Vertex[x=1,y=0, Lpos=90,L={b_2}]{b}
              \Vertex[x=2,y=0, Lpos=90,L={b_3}]{c} \Vertex[x=1,y=-1, Lpos=-90,L={b_4}]{d}

              \Edge (d)(a)
              \Edge (d)(c)              
        \end{tikzpicture}
    \arrow[dr, dashed, hook, "g_1"]& \\
    \begin{tikzpicture}[baseline={(current bounding box.center)}]
              \SetGraphUnit{1}
              \GraphInit[vstyle=Welsh]
              \renewcommand*{\VertexSmallMinSize}{1pt}
              \SetVertexMath
              \SetVertexLabel
              \tikzset{EdgeStyle/.style = {->,> = latex'}}

              \Vertex[x=0,y=0,Lpos=-90,L={a_1}]{a}
              \Vertex[x=1,y=0, Lpos=-90,L={a_2}]{b}
              \Vertex[x=2,y=0, Lpos=-90,L={a_3}]{c}
        \end{tikzpicture}
     \arrow[ur, hook, "f_1"] \arrow[dr, hook, "f_2"']& & ??\\ 
    &  \begin{tikzpicture}[baseline={(current bounding box.center)}]
              \SetGraphUnit{1}
              \GraphInit[vstyle=Welsh]
              \renewcommand*{\VertexSmallMinSize}{1pt}
              \SetVertexMath
              \SetVertexLabel
              \tikzset{EdgeStyle/.style = {->,> = latex'}}

              \Vertex[x=0,y=0, Lpos=90,L={c_1}]{a}
              \Vertex[x=1,y=0, Lpos=90,L={c_2}]{b}
              \Vertex[x=2,y=0, Lpos=90,L={c_3}]{c} \Vertex[x=1,y=-1, Lpos=-90,L={c_4}]{d}

              \Edge (d)(b)
              \Edge (d)(c)              
        \end{tikzpicture}\arrow[ur, dashed, hook, "g_2"']&
    \end{tikzcd}
    \caption{Failure of amalgamation for finite forests}\label{fig_noAmalgam}
\end{figure}
\end{EX}

The configuration exhibited in the preceding example is, in fact, the only obstruction to amalgamation of finite forests.

\begin{THM}\label{thm_TreeAmalgam}
    Let $\bA, \bB, \bC$ be finite forests, and let $\alpha \colon \bA \embedsto \bB$ and $\beta \colon \bA \embedsto \bC$ be embeddings. Then $\bB$ and $\bC$ cannot be amalgamated over $\bA$ if and only if the \emph{non-amalgamation condition} is satisfied, \ie,     
    there exist nodes $a^\ast,b^\ast,c^\ast \in A$, which are pairwise incomparable, and nodes $d^\ast \in B \setminus \alpha(A)$ and $e^\ast \in C \setminus \beta(A)$ such that
    \[d^\ast <_\bB \alpha(a^\ast),\; d^\ast <_\bB \alpha(b^\ast),\; d^\ast \parallel_\bB \alpha(c^\ast) \qquad \mbox{and} \qquad e^\ast <_\bC \beta(a^\ast),\; e^\ast <_\bC \beta(c^\ast),\; e^\ast \parallel_\bC \beta(b^\ast).\]
\end{THM}

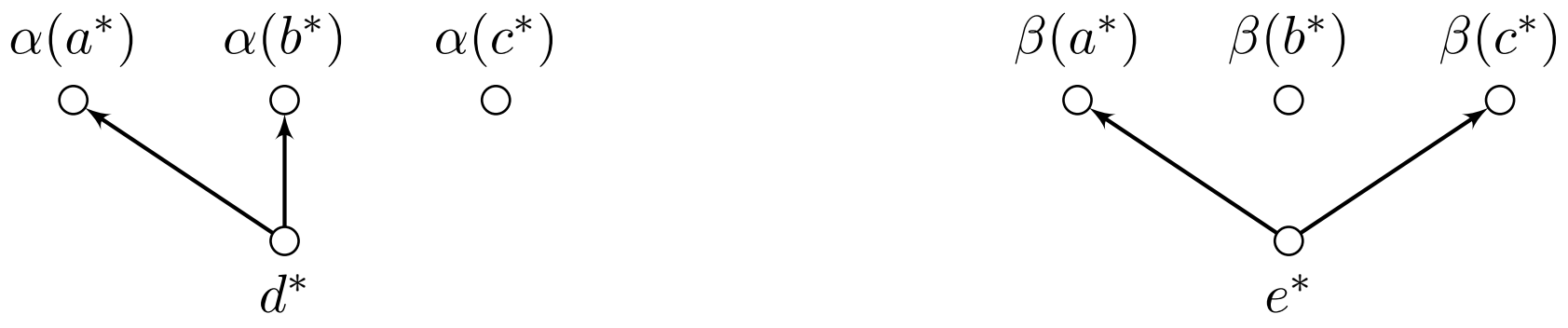
\begin{figure}[h!]
    \centering
    \begin{subfigure}[b]{0.45\textwidth}   
    \centering
    \begin{tikzpicture}[baseline={(current bounding box.center)}]
              \SetGraphUnit{1}
              \GraphInit[vstyle=Welsh]
              \renewcommand*{\VertexSmallMinSize}{1pt}
              \SetVertexMath
              \SetVertexLabel
              \tikzset{EdgeStyle/.style = {->,> = latex'}}

              \Vertex[x=-0.5,y=0,Lpos=90,L={\alpha(a^\ast)}]{a}
              \Vertex[x=1,y=0, Lpos=90,L={\alpha(b^\ast)}]{b}
              \Vertex[x=2.5,y=0, Lpos=90,L={\alpha(c^\ast)}]{c}
              \Vertex[x=1,y=-1, Lpos=-90,L={d^\ast}]{d}

              \Edge (d)(a)
              \Edge (d)(b)  
        \end{tikzpicture}  
    \end{subfigure}
    \begin{subfigure}[b]{0.45\textwidth}
    \centering
        \begin{tikzpicture}[baseline={(current bounding box.center)}]
              \SetGraphUnit{1}
              \GraphInit[vstyle=Welsh]
              \renewcommand*{\VertexSmallMinSize}{1pt}
              \SetVertexMath
              \SetVertexLabel
              \tikzset{EdgeStyle/.style = {->,> = latex'}}

              \Vertex[x=-0.5,y=0,Lpos=90,L={\beta(a^\ast)}]{a}
              \Vertex[x=1,y=0, Lpos=90,L={\beta(b^\ast)}]{b}
              \Vertex[x=2.5,y=0, Lpos=90,L={\beta(c^\ast)}]{c}
              \Vertex[x=1,y=-1, Lpos=-90,L={e^\ast}]{e}

              \Edge (e)(a)
              \Edge (e)(c)              
        \end{tikzpicture}
    \end{subfigure}
    \caption{The non-amalgamation condition}
\end{figure}
\begin{proof}
    ``$\Leftarrow$'': We argue along the lines of Example~\ref{ex_noAP}. Suppose for a contradiction that there exist a forest $\bD=(D,<_\bD)$ and embeddings 
    $g_1\colon \bB\hookrightarrow \bD$, $g_2\colon \bC\hookrightarrow \bD$ such that $g_1\circ\alpha=g_2\circ\beta=:\gamma$. Set $x:=g_1(d^*)$ and $y:=g_2(e^*)$. Given that $x,y<_\bD\gamma(a^*)$, $x$ and $y$ must be either equal or comparable.
    \begin{enumerate}
        \item If $x=y$ or $x<_\bD y$, then $x<_\bD\gamma(c^*)$. This contradicts the fact that $g_1$ is an embedding, since $d^*\not<_\bB\alpha(c^*)$.
        \item If $y<_\bD x$, then $y<_\bD\gamma(b^*)$, contradicting the fact that $g_2$ is an embedding, since $e^*\not<_\bC\beta(b^*)$.
    \end{enumerate}

\smallskip
    ``$\Rightarrow$'': We argue by contraposition. Suppose that the non-amalgamation condition is not satisfied. We proceed to construct an amalgam of $\bB$ and $\bC$ over $\bA$.

    Without loss of generality, by adjoining a new least element to each of $\bA$, $\bB$, and $\bC$, we may assume that all three forests are rooted trees and that $\alpha$ and $\beta$ map the root of $\bA$ to the roots of $\bB$ and $\bC$, respectively.
    
    Indeed, adjoining roots does not interfere with the non-amalgamation condition. Moreover, an amalgam of the extended forests restricts to an amalgam of the original ones.

    For each $a\in A$, let $A_a$ denote the (possibly empty) set of children of $a$ in $\bA$, and write $A_a=\{a_1,a_2,\ldots,a_l\}$. Define $b_i:= \alpha(a_i)$ and $c_i := \beta(a_i)$ for all $i \in \{1, 2, \dots, l\}$, and set $b:= \alpha(a)$ and $c:= \beta(a)$. 
    
    For each nonempty $X \subseteq \alpha(A_a) = \{b_1, b_2, \dots, b_l\}$, define
    \[S_{X,b} := \{s \in B \mid (\forall x \in X)\,(b <_\bB s <_\bB x) \,\land\, (\forall x' \in \alpha(A_a) \setminus X)\,(s \parallel_\bB x')\}.\]
    Analogously, for each nonempty $Y \subseteq \beta(A_a) = \{c_1, c_2, \dots, c_l\}$, define
    \[T_{Y,c} := \{t \in C \mid (\forall y \in Y)\,(c <_\bC t <_\bC y) \,\land\, (\forall y' \in \beta(A_a) \setminus Y)\,(t \parallel_\bC y')\}.\]
     Since $X$ and $Y$ are nonempty, both $S_{X,b}$ and $T_{Y,c}$ are linearly ordered.
     
Next, for each $a \in A$ define the collections \[\overline{S}_b := \{X \subseteq \alpha(A_a) \mid X\neq\emptyset,\ S_{X,b} \not= \emptyset\}\quad \mbox{and} \quad \overline{T}_c := \{Y \subseteq \beta(A_a) \mid Y\neq\emptyset,\ T_{Y,c} \not= \emptyset\},\] where again $b := \alpha(a)$ and $c := \beta(a)$.

\begin{CLM}\label{clm_trichotomy}
    For every $b\in\im(\alpha)$ and all
    $X,X'\in\overline{S}_b$, we have
    \[
        X\subseteq X',\quad X'\subseteq X,
        \quad\mbox{or}\quad X\cap X'=\emptyset.
    \]
    Analogously, for every $c\in\im(\beta)$ and all
    $Y,Y'\in\overline{T}_c$, we have
    \[
        Y\subseteq Y',\quad Y'\subseteq Y,
        \quad\mbox{or}\quad Y\cap Y'=\emptyset.
    \]
\end{CLM}

\begin{claimproof}
    Fix $b\in\im(\alpha)$. Let $X,X'\in\overline{S}_b$ and suppose that $X\cap X'\neq\emptyset$. Pick $s\in S_{X,b}$,
    $s'\in S_{X',b}$ and $x\in X\cap X'$. Since $s,s'<_\bB x$, the nodes $s$ and $s'$ are
    either equal or comparable.

    If $s=s'$, then $X=X'$. If $s<_\bB s'$, then, by transitivity and the definitions of $S_{X,b}$ and $S_{X',b}$, we have $X'\subseteq X$. Similarly, if $s'<_\bB s$, then $X\subseteq X'$.

    The argument for $\overline{T}_c$ is analogous.
\end{claimproof}

   We now combine the information encoded in the families $\overline{S}_{\alpha(a)}$ and $\overline{T}_{\beta(a)}$ by defining, for each $a\in A$,
   \[\overline{U}_a := \{\alpha^{-1}(X) \mid X \in \overline{S}_{\alpha(a)}\} \cup \{\beta^{-1}(Y) \mid Y \in \overline{T}_{\beta(a)}\}.\]
    
    \begin{CLM}\label{clm_trichotomy0}
    For every $a\in A$ and all $Z,Z'\in\overline{U}_a$, we have
        \[Z \subseteq Z',\; Z' \subseteq Z,\; \mbox{or}\; Z\cap Z' = \emptyset. \]
    \end{CLM}

    \begin{claimproof}
        Suppose for a contradiction that there exist $Z,Z' \in \overline{U}_a$ for some $a \in A$ such that\[
        Z\setminus Z'\neq\emptyset,\quad
        Z'\setminus Z\neq\emptyset,\quad
        Z\cap Z'\neq\emptyset.
        \]
        By Claim~\ref{clm_trichotomy}, we may assume without loss of generality that $Z = \alpha^{-1}(X)$  and $Z' = \beta^{-1}(Y)$ for some $X \in \overline{S}_{\alpha(a)}$ and $Y \in \overline{T}_{\beta(a)}$.
        
        Pick $u_1 \in Z \setminus Z'$, $u_2 \in Z \cap Z'$, and $u_3 \in Z' \setminus Z$. These are distinct children of $a$ and hence pairwise incomparable. Pick also $s\in S_{X,\alpha(a)}$ and $t\in T_{Y,\beta(a)}$. Then $s\notin\alpha(A)$ and $t\notin\beta(A)$, and
        \begin{align*}
            &s <_\bB \alpha(u_1),\; s <_\bB \alpha(u_2),\; s \parallel_\bB \alpha(u_3),\\
            &t <_\bC \beta(u_2),\; t<_\bC \beta(u_3),\; t \parallel_\bC \beta(u_1).
        \end{align*}
        Thus the non-amalgamation condition is satisfied with $a^\ast = u_2, b^\ast = u_1, c^\ast = u_3, d^\ast = s$, and $e^\ast = t$, a contradiction.       
    \end{claimproof}

    To construct an amalgam $\bD := (D, <_\bD)$ of $\bB$ and $\bC$ over $\bA$, we begin by using the information encoded in the families $\overline{U}_a$, for $a \in A$, to define an intermediate structure $\bD_0:=(D_0, <_{\bD_0})$, into which $\bA$ naturally embeds. This structure will serve as a scaffold that we will gradually enrich to obtain the desired amalgam.

    Throughout the construction, we assume without loss of generality that $A$, $B$ and $C$ are pairwise disjoint and that all newly introduced nodes are distinct from one another and from the nodes of $A$, $B$ and $C$.

    \subsection*{Phase 1  -- \texorpdfstring{$\bD_0$}{D0}:}
    Define \[D_0:= A \cup \bigcup\limits_{a \in A} \overline{U}_a.\]
    
   We begin with the order $<_\bA$ on $A$ and extend it to a strict order $<_{\bD_0}$ on $D_0$ as follows. For each fixed $a \in A$:
    \begin{itemize}
        \item For all distinct $Z,Z' \in \overline{U}_a$:
        \begin{itemize}
            \item Set $Z <_{\bD_0} Z'$ if $Z' \subset Z$;
            \item Set $Z \parallel_{\bD_0} Z'$ if $Z \cap Z' = \emptyset$.
        \end{itemize}
        \item For each $Z \in \overline{U}_a$:
        \begin{itemize}
            \item Set $a <_{\bD_0} Z$;
            \item For all $z \in A_a$, set $Z <_{\bD_0} z$ if $z \in Z$, and $Z \parallel_{\bD_0} z$ otherwise.
        \end{itemize}
    \end{itemize}
    Finally, take the transitive closure of $<_{\bD_0}$. Since, by Claim~\ref{clm_trichotomy0}, for each $a \in A$ any two members of $\overline{U}_a$ are either nested or disjoint, the newly introduced nodes between $a$ and its children preserve the forest property. Thus, $\bD_0$ is a rooted tree, and the inclusion of $\bA$ into $\bD_0$ is an embedding. 
    
    \subsection*{Phase 2 -- \texorpdfstring{$\bD_1$}{D1}:} For each $a \in A$, replace each node $Z\in\overline{U}_a$ by a chain $P_Z$ with
    \[
    l_Z:=\max\{|S_{\alpha(Z),\alpha(a)}|,\,|T_{\beta(Z),\beta(a)}|\}
    \] nodes. 
    Note that one of the sets $S_{\alpha(Z),\alpha(a)}$, $T_{\beta(Z),\beta(a)}$
    may be empty, but never both.

    Place $P_Z$ where $Z$ was: above $a$ and below the elements of $Z$, with each node of $P_Z$ in the same relation to every node of $A$ as $Z$ was in $\bD_0$. Moreover, for distinct $Z$ and $Z'$, let  the nodes of $P_Z$ and $P_{Z'}$ be related as $Z$ and $Z'$ were in $\bD_0$. 
    
    Denote the resulting rooted tree by $\bD_1=(D_1,<_{\bD_1})$. Let
    \[
    \widehat B:=\alpha(A)\cup\bigcup_{a\in A}\ \bigcup_{X\in\overline{S}_{\alpha(a)}}S_{X,\alpha(a)}
    \]
    be endowed with the order induced from $\bB$, and define $g_1^0\colon\widehat B\to\bD_1$ as follows:
    \begin{itemize}
        \item $g_1^0(\alpha(u)):=u$ for all $u\in A$;
        \item For each $a\in A$ and each $Z\in\overline{U}_a$, the map $g_1^0$ maps the chain $S_{\alpha(Z),\alpha(a)}$, in increasing order, onto the first $|S_{\alpha(Z),\alpha(a)}|$ nodes of $P_Z$.
    \end{itemize}
    
    Define $\widehat C$ and $g_2^0\colon \widehat C\to\bD_1$ analogously. 

    By construction, $g_1^0$ is injective and preserves and reflects the order on $\alpha(A)$ and within each individual chain. For every $s\in S_{X,\alpha(a)}$ and $u\in A$, we have
    \[
        \alpha(u)<_\bB s \iff u\leq_\bA a
        \qquad\text{and}\qquad
        s<_\bB\alpha(u) \iff
        (\exists x\in X)\; x\leq_\bB\alpha(u).
    \]
    The relative order of distinct chains associated with the same node of $A$ is determined by reverse strict inclusion of their indexing sets, with disjoint indexing sets corresponding to incomparable chains, while for chains associated with distinct nodes of $A$ it is determined by the above equivalences. Since these relations are preserved in $\bD_1$, it follows that $g_1^0$ is an embedding. Analogously, $g_2^0$ is an embedding, and $g_1^0\circ\alpha=g_2^0\circ\beta$.

    In the final phase, we extend $g_1^0$ and $g_2^0$ to embeddings $g_1$ and $g_2$ defined on the whole of $B$ and $C$, respectively, so that $g_1\circ\alpha=g_2\circ\beta$ holds.

    \subsection*{Phase 3 -- \texorpdfstring{$\bD$}{D}:} First observe that $\widehat B$ is precisely the downward closure of $\alpha(A)$ in $\bB$.
    
    Indeed, every node of $\widehat B$ lies below or belongs to $\alpha(A)$ by definition. Conversely, let $s\in B\setminus\alpha(A)$ lie below some node of $\alpha(A)$. Since $\bB$ is a finite rooted tree whose root belongs to $\alpha(A)$, there exists a largest node $\alpha(a)$ of $\alpha(A)$ below $s$. By the choice of $a$, the set
    \[
        X:=\{x\in\alpha(A_a)\mid s<_\bB x\}
    \]
    is nonempty, and $s$ is incomparable to every node of $\alpha(A_a)\setminus X$. Thus, $s\in S_{X,\alpha(a)}\subseteq\widehat B$.

    We call the nodes of $B\setminus\widehat B$ \emph{free}. For each free node $v$, there exists a largest node $f(v)\in\widehat B$ below $v$. Free nodes $w$ of $\bC$ and $f(w)\in\widehat C$ are defined analogously.
    Let
    \[
        B':=B\setminus\widehat B
        \qquad\text{and}\qquad
        C':=C\setminus\widehat C.
    \]
    We then define $\bD := (D, <_\bD)$ as follows.
    \begin{itemize}
        \item Set $D:=D_1\cup B'\cup C'$.
    
        \item Let $<_{\bD_1}\subseteq <_\bD$.
    
        \item For $d\in D_1$ and $v\in B'$, set $d<_\bD v$ if $d\leq_{\bD_1}g_1^0(f(v))$, and $d\parallel_\bD v$ otherwise. Similarly, for $d\in D_1$ and $w\in C'$, set $d<_\bD w$ if $d\leq_{\bD_1}g_2^0(f(w))$, and $d\parallel_\bD w$ otherwise. In particular, no node of $D_1$ lies above a node of $D\setminus D_1$.
    
        \item For all $v,v'\in B'$, set $v<_\bD v'$ if and only if $v<_\bB v'$. Analogously, for all $w,w'\in C'$, set $w<_\bD w'$ if and only if $w<_\bC w'$.
    
        \item For every $v\in B'$ and $w\in C'$, let $v\parallel_\bD w$.
    \end{itemize}
    
    Observe that any two comparable free nodes $v,v'$ of $\bB$ satisfy $f(v)=f(v')$, and analogously for free nodes of $\bC$. Consequently, $\bD$ is a rooted tree.

    Define
    \[
        g_1:=g_1^0\cup\mathrm{id}_{B\setminus\widehat B}
        \quad\mbox{and}\quad
        g_2:=g_2^0\cup\mathrm{id}_{C\setminus\widehat C}.
    \]
    
    By construction, these maps preserve and reflect the order on $\widehat B$ and $\widehat C$, respectively, as well as the order between free nodes of the respective forests.

    Moreover, for every $y\in\widehat B$ and every free node $v$ of $\bB$, we have
    \[
        y<_\bB v
        \iff y\leq_\bB f(v)
        \iff g_1(y)<_\bD g_1(v).
    \]
    The analogous equivalence holds for $\bC$. Since no free node lies below a node of $\widehat B$
    or $\widehat C$, respectively, it follows that $g_1$ and $g_2$ are embeddings.

    Finally, since $g_1\circ\alpha=g_2\circ\beta$, the rooted tree $\bD$ is an amalgam of $\bB$ and $\bC$ over $\bA$.
\end{proof}

\begin{REM}\label{rem_strong_amalgam}
Whenever two finite forests admit an amalgam over a common induced subforest, they also admit a \emph{strong amalgam} over it. Indeed, in Phase 2 of the preceding construction, it suffices
to set
\[
    l_Z:=|S_{\alpha(Z),\alpha(a)}| + |T_{\beta(Z),\beta(a)}|
\]
and to map the two chains into disjoint consecutive segments of $P_Z$. The remainder of the construction is unchanged, and the resulting embeddings satisfy
\[
    g_1(B)\cap g_2(C)=g_1(\alpha(A))=g_2(\beta(A)).
\]
\end{REM}

\section{Probabilistic Construction of the Random Forest}\label{sec_algorithm}

We construct inductively an increasing sequence of finite forests of the form \[\bF_i \coloneqq  (F_i, \prec_i, \parallel_i),\] where $F_i \coloneqq  \{1, 2, \dots, i\}$, and $\prec_i$ and $\parallel_i$ are the strict forest order and its associated irreflexive incomparability relation on $F_i$, respectively.

Initially, we set $\prec_1 \coloneqq  \emptyset$ and $\parallel_1 \coloneqq \emptyset$, thus defining $\bF_1$. Assuming inductively that $\bF_j$ has been fully determined for some $j \geq 1$, we construct $\bF_{j+1}$ by successively deciding, whenever possible at random (according to predefined, not necessarily uniform probabilities), which of the following three mutually exclusive possibilities holds for each $i \in F_j$: \[i \prec_{j+1} j + 1,\quad j+1 \prec_{j+1} i, \quad i \parallel_{j+1} j+1.\]
Throughout the process, the relations determined so far admit a forest completion on $F_{j+1}$ extending $\bF_j$, as we show in Theorem~\ref{thm_admissible}. 

This step-by-step process, in which $\prec_{j+1}$ and $\parallel_{j+1}$ are progressively determined, is called the $(j+1)$\textsuperscript{st} \emph{stage} of the overall construction. The stage consists of $j$ \emph{steps}, indexed by $i = 1, \ldots, j$ in this order. A node $a \in F_j$ is said to be \emph{resolved} within the current stage once its relation to $j+1$ has been determined. Each node $i$ is resolved at the latest by the end of step $i$, possibly during an earlier step of the same stage.

At each stage, we retain all previously determined relations, so that $\prec_j\subseteq\prec_{j+1}$ and $\parallel_j\subseteq\parallel_{j+1}$. The order of the steps follows the \emph{natural enumeration} of the $2$-element subsets of $\NN$ defined by Droste and Kuske~\cite{DroKus03Random}. This enumeration is obtained by concatenating the finite sequences $s_2,s_3,s_4,\dots$, where \[s_j \coloneqq  (\{1, j\},\{2, j\}, \dots,\{j-1, j\}) \quad \text{for } j \geq 2.\] Example~\ref{ex_5thStage} illustrates how the order of resolution can
differ from this enumeration.

The first $i-1$ steps of the $(j+1)$\textsuperscript{st} stage need not uniquely determine how to resolve $i$. Whenever more than one admissible outcome remains, the construction chooses one at random, taking into account all information available at the current stage. In particular, the first step of each stage is unrestricted: the relation between $1$ and $j+1$ is chosen at random from the three possible outcomes.

\subsection*{Collecting information}

Consider the $(j+1)$\textsuperscript{st} stage of the construction, where $j\geq1$. To determine whether the relation between $a \in \{1, 2, \dots, j\}$ and $b\coloneqq  j+1$ is forced or admits a random choice, we collect all information relevant to that decision. This information is encoded by the \emph{situations} (1)--(9), as visualised in Figure~\ref{fig_situations}, in which $a$ and $b$ may find themselves.

More precisely, we say that $a$ and $b$ \emph{satisfy} situation ($k$), for $k \in \{1,2, \dots, 9\}$, if there exists an already resolved node $x \in \{1, 2, \dots, j\} \setminus \{a\}$ that \emph{witnesses} $(k)$, as follows:
\[
\begin{array}{c|ccc}
 & x \prec_{j+1} b & b \prec_{j+1} x & b \parallel_{j+1} x \\ \hline
a \prec_j x      & (1) & (7) & (6) \\
x \prec_j a      & (8) & (2) & (4) \\
a \parallel_j x  & (3) & (5) & (9)
\end{array}.
\]
A given situation may have multiple witnesses. Each already resolved node $x \in \{1, 2, \dots, j\}$ can witness at most one of the nine situations for a given pair $a$ and $b$.

\begingroup
\renewcommand\thesubfigure{\arabic{subfigure}}

\begin{figure}[!h]
    \centering
    \begin{subfigure}[b]{0.30\textwidth}
        \centering
        \begin{tikzpicture}[baseline={(current bounding box.center)}]
              \SetGraphUnit{1}
              \GraphInit[vstyle=Welsh]
              \renewcommand*{\VertexSmallMinSize}{1pt}
              \SetVertexMath
              \SetVertexLabel
              \tikzset{EdgeStyle/.style = {->,> = latex'}}
                            
              \Vertex[x=0,y=-2,Lpos=180,L={a}]{a}
              \Vertex[x=2,y=0, Lpos=0,L={b}]{b}
              \Vertex[x=2,y=-1, Lpos=0,L={x}]{x}

              \Edge[style={->,> = latex'}](a)(x)
              \Edge (x)(b)
        \end{tikzpicture}
    \caption{} 
    
    \end{subfigure}
    \begin{subfigure}[b]{0.30\textwidth}
        \centering
        \begin{tikzpicture}[baseline={(current bounding box.center)}]
              \SetGraphUnit{1}
              \GraphInit[vstyle=Welsh]
              \renewcommand*{\VertexSmallMinSize}{1pt}
              \SetVertexMath
              \SetVertexLabel
              \tikzset{EdgeStyle/.style = {->,> = latex'}}

              \Vertex[x=0,y=2, Lpos=180,L={a}]{a}
              \Vertex[x=2,y=0, Lpos=0,L={b}]{b}
              \Vertex[x=2,y=1, Lpos=0,L={x}]{x}

              \Edge[style={->,> = latex'}](x)(a)
              \Edge (b)(x)
        \end{tikzpicture}
    \caption{} 
    
    \end{subfigure}
    \begin{subfigure}[b]{0.30\textwidth}
        \centering
        \begin{tikzpicture}[baseline={(current bounding box.center)}]
              \SetGraphUnit{1}
              \GraphInit[vstyle=Welsh]
              \renewcommand*{\VertexSmallMinSize}{1pt}
              \SetVertexMath
              \SetVertexLabel

              \Vertex[x=0,y=0,Lpos=180,L={a}]{a}
              \Vertex[x=2,y=0, Lpos=0,L={b}]{b}
              \Vertex[x=2,y=-2, Lpos=-90,L={x}]{x}
              
              \Edge[style = {->,> = latex'}](x)(b)
              \Edge[style ={dashed}](x)(a)
        \end{tikzpicture}
    \caption{} 
    
    \end{subfigure}
    
    \bigskip
    \begin{subfigure}[b]{0.30\textwidth}
        \centering
        \begin{tikzpicture}[baseline={(current bounding box.center)}]
              \SetGraphUnit{1}
              \GraphInit[vstyle=Welsh]
              \renewcommand*{\VertexSmallMinSize}{1pt}
              \SetVertexMath
              \SetVertexLabel

              \Vertex[x=0,y=0,Lpos=180,L={a}]{a}
              \Vertex[x=2,y=0, Lpos=0,L={b}]{b}
              \Vertex[x=0,y=-2, Lpos=-90,L={x}]{x}

              \Edge[style = {->,> = latex'}](x)(a)
              \Edge[style = {dashed}](x)(b)
        \end{tikzpicture}
    \caption{}
    \end{subfigure}
    \begin{subfigure}[b]{0.30\textwidth}
        \centering
        \begin{tikzpicture}[baseline={(current bounding box.center)}]
              \SetGraphUnit{1}
              \GraphInit[vstyle=Welsh]
              \renewcommand*{\VertexSmallMinSize}{1pt}
              \SetVertexMath
              \SetVertexLabel

              \Vertex[x=0,y=0, Lpos=180,L={a}]{a}
              \Vertex[x=2,y=0, Lpos=0,L={b}]{b}
              \Vertex[x=2,y=2, Lpos=90,L={x}]{x}

              \Edge[style={dashed}](x)(a)
              \Edge[style={->,> = latex'}](b)(x)
        \end{tikzpicture}
    \caption{} 
    
    \end{subfigure}
    \begin{subfigure}[b]{0.30\textwidth}
        \centering
        \begin{tikzpicture}[baseline={(current bounding box.center)}]
              \SetGraphUnit{1}
              \GraphInit[vstyle=Welsh]
              \renewcommand*{\VertexSmallMinSize}{1pt}
              \SetVertexMath
              \SetVertexLabel

              \Vertex[x=0,y=0, Lpos=180,L={a}]{a}
              \Vertex[x=2,y=0, Lpos=0,L={b}]{b}
              \Vertex[x=0,y=2, Lpos=90,L={x}]{x}
              
              \Edge[style = {->,> = latex'}](a)(x)
              \Edge[style ={dashed}](x)(b)
        \end{tikzpicture}
    \caption{}
    
    \end{subfigure}
    
    \bigskip
    \begin{subfigure}[b]{0.30\textwidth}
        \centering
        \begin{tikzpicture}[baseline={(current bounding box.center)}]
              \SetGraphUnit{1}
              \GraphInit[vstyle=Welsh]
              \renewcommand*{\VertexSmallMinSize}{1pt}
              \SetVertexMath
              \SetVertexLabel
              \tikzset{EdgeStyle/.style = {->,> = latex'}}

              \Vertex[x=0,y=0,Lpos=180,L={a}]{a}
              \Vertex[x=2,y=0, Lpos=0,L={b}]{b}
              \Vertex[x=1,y=2, Lpos=90,L={x}]{x}

              \Edge (a)(x)
              \Edge (b)(x)
        \end{tikzpicture}
    \caption{}
    \end{subfigure}
    \begin{subfigure}[b]{0.30\textwidth}
        \centering
        \begin{tikzpicture}[baseline={(current bounding box.center)}]
              \SetGraphUnit{1}
              \GraphInit[vstyle=Welsh]
              \renewcommand*{\VertexSmallMinSize}{1pt}
              \SetVertexMath
              \SetVertexLabel
              \tikzset{EdgeStyle/.style = {->,> = latex'}}

              \Vertex[x=0,y=0,Lpos=180,L={a}]{a}
              \Vertex[x=2,y=0, Lpos=0,L={b}]{b}
              \Vertex[x=1,y=-2, Lpos=-90,L={x}]{x}

              \Edge (x)(a)
              \Edge (x)(b)
        \end{tikzpicture}
    \caption{} 
    \end{subfigure}
    \begin{subfigure}[b]{0.30\textwidth}
        \centering
        \begin{tikzpicture}[baseline={(current bounding box.center)}]
              \SetGraphUnit{1}
              \GraphInit[vstyle=Welsh]
              \renewcommand*{\VertexSmallMinSize}{1pt}
              \SetVertexMath
              \SetVertexLabel
              \tikzset{EdgeStyle/.style = {-,> = latex'}}

              \Vertex[x=0,y=0,Lpos=180,L={a}]{a}
              \Vertex[x=2,y=0, Lpos=0,L={b}]{b}
              \Vertex[x=1,y=-2, Lpos=-90,L={x}]{x}

              \Edge[style={dashed}](x)(a)
              \Edge[style={dashed}](x)(b)
        \end{tikzpicture}
    \caption{} 
    \end{subfigure}

    \caption{Situations (1)--(9) in which $a$ and $b$ may find themselves before their relation is determined. 
    An arrow from $u$ to $v$ indicates $u \prec_{j+1} v$, and a dashed line between them indicates their incomparability in $\bF_{j+1}$.}
    \label{fig_situations}
\end{figure}
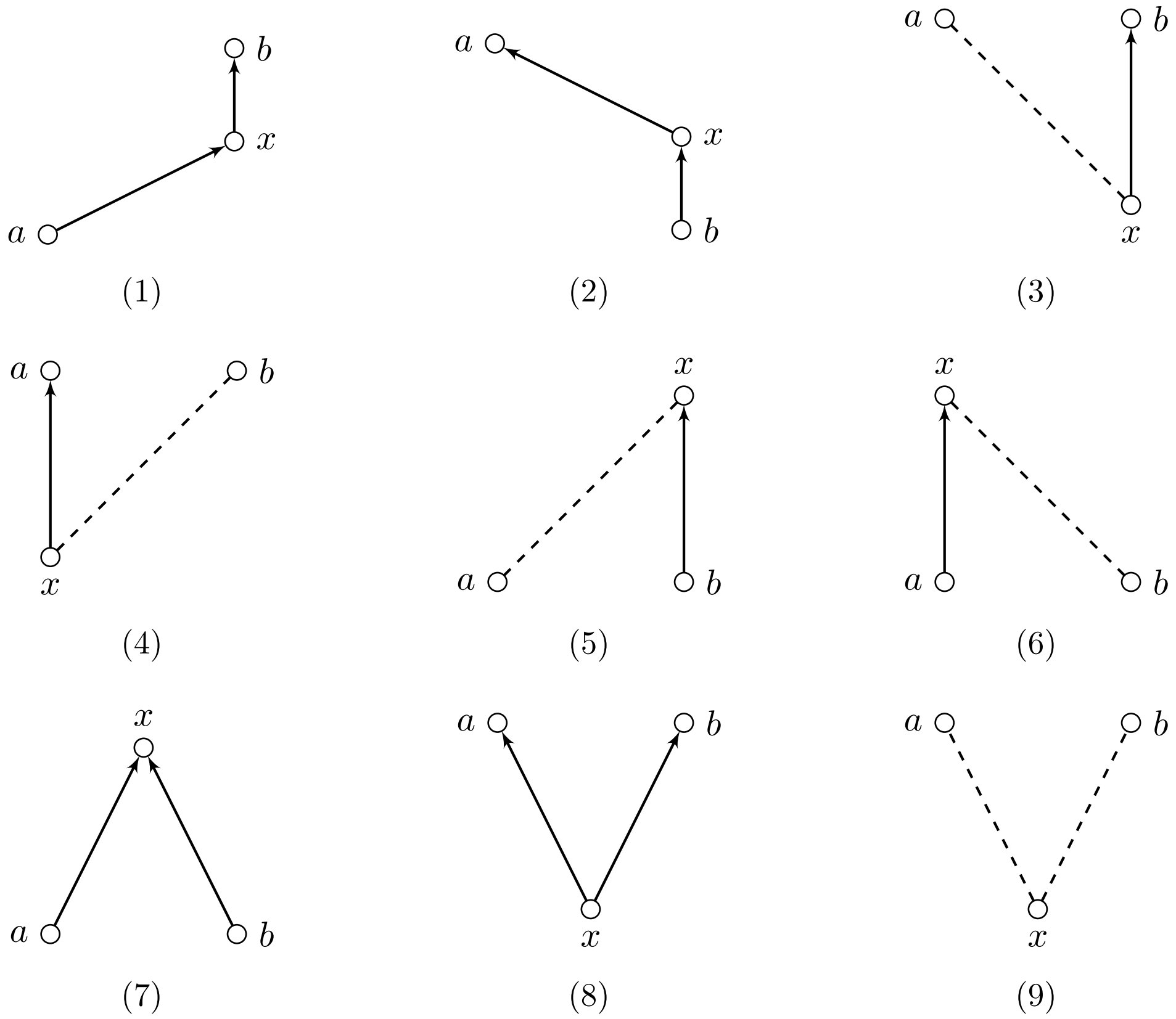

\endgroup

On their own, situations (1)--(4) force a unique decision, situations (5)--(7) eliminate precisely one of the three possible decisions, whereas situations (8)--(9) impose no restrictions. More specifically:
\begin{itemize}
    \item (1) implies that $a \prec_{j+1} b$;
    \item (2) implies that $b \prec_{j+1} a$;
    \item (3) and (4) both imply that $a \parallel_{j+1} b$;
    \item (5) implies that either $b \prec_{j+1} a$ or $a \parallel_{j+1} b$;
    \item (6) implies that either $a \prec_{j+1} b$ or $a \parallel_{j+1} b$;
    \item (7) implies that either $a \prec_{j+1} b$ or $b \prec_{j+1} a$;
    \item (8) and (9), on their own, impose no restrictions.
\end{itemize}

Conversely, for each witness $x$ the outcomes listed above are exactly those for which $\{a, x, b\}$  is a forest. Since the forest axioms involve at most three points, a complete assignment of relations between $b$ and $F_j$ yields a forest if and only if, for all distinct $a,x \in F_j$, the relation between $a$ and $b$ is allowed by the situation that $x$ witnesses for $a$ and $b$.

The crucial question is whether the restrictions imposed by simultaneously occurring situations can always be satisfied. To address this, we establish that the relations determined at any point during the construction admit a forest completion.

\begin{REM}
Given the nature of situations (8) and (9), we exclude them from our further considerations.
\end{REM}

At step $i$ of the $(j+1)$\textsuperscript{st} stage, the construction  makes a single \emph{forward pass} through the nodes $i+1, \ldots, j$ in increasing order. When it reaches an unresolved node $a$, it resolves it if the situations witnessed at that point for $a$ and $b$ allow exactly one outcome. After the pass, if $i$ is still unresolved, the construction resolves it according to the situations then witnessed for $i$ and $b$, choosing at random among the  allowed outcomes if there is more than one. In the arguments below, we refer to the actual order of resolution, which may differ from the order prescribed by the natural enumeration.

\begin{THM}\label{thm_admissible}
    Let $j \geq 1$ and suppose $\bF_j$ is a forest. At every point of stage $j+1$, the relations determined so far admit a forest completion on $F_{j+1}$ extending $\bF_j$.
\end{THM}

\begin{proof}
    Let us prove by induction on the steps of the stage that the partial assignment remains admissible throughout. At the beginning of the stage, adjoining $b := j+1$ as an isolated node gives a forest completion. Suppose that the partial assignment is admissible at the beginning of step $i$, and let $R$ be the set of nodes already resolved at that time. 

    Every forest completion of the current partial assignment respects the restrictions imposed by the situations witnessed so far. Thus, whenever the construction resolves a node during the forward pass, every such completion already realises the assigned relation. It follows that the partial assignment remains admissible throughout the pass and that its set of forest completions is the same as at the beginning of step $i$. The same argument applies if the outcome for $i$ is forced after the pass.

    It remains to consider the case in which the construction makes a random choice at $i$. Fix any outcome for $i$ and $b$ allowed by the situations witnessed by the end of the pass. This outcome, together with the relations already determined on $R\cup\{i\}$ and on $R\cup\{b\}$, defines a forest $\bH$ on $H := R\cup\{i,b\}$. Indeed, the relations on $R\cup\{i\}$ are inherited from $\bF_j$, while those on $R\cup\{b\}$ are inherited from a forest completion whose existence is guaranteed by the induction hypothesis. Thus, the only triples requiring verification are those of the form $\{r,i,b\}$ with $r\in R$. For each such $r$, the chosen outcome for the pair $i$ and $b$ respects the restriction imposed by the situation witnessed by $r$ for $i$ and $b$. Hence the forest axioms hold on $\{r,i,b\}$.

    Suppose, for a contradiction, that the relation fixed between $i$ and $b$ admits no forest completion on $F_{j+1}$. Then $\bF_j$ and $\bH$ cannot be amalgamated over their common induced subforest on $R\cup\{i\}$. Indeed, by the remark following Theorem~\ref{thm_TreeAmalgam}, any such amalgam could be chosen to be strong, and restricting it to the images of $F_j$ and $b$ would yield a forest  completion on $F_{j+1}$. The resulting completion would also respect every decision made during the forward pass, since each such decision was forced.

    By Theorem~\ref{thm_TreeAmalgam}, there exist a node $a\in F_j\setminus(R\cup\{i\})$ and three pairwise incomparable nodes $x,y,z\in R\cup\{i\}$ such that
        \[
            a\parallel_j x,\quad a\prec_j y,\quad a\prec_j z,
            \quad
            b\prec_{j+1} x,\quad b\parallel_{j+1} y,\quad
            b\prec_{j+1} z.
        \]
    Thus $x$, $y$, and $z$ witness situations (5), (6), and (7), respectively, for $a$ and $b$. If all three belonged to $R$, then already at the beginning of step $i$ no relation between $a$ and $b$ would have been compatible with all three situations. This contradicts the induction hypothesis. Hence one of $x,y,z$ is $i$, and the other two belong to $R$.

    The two witnesses in $R$ already force a unique relation between $a$ and $b$ at the beginning of step $i$, since any two of (5), (6), and (7) allow exactly one common outcome. Namely, (5)\&(6) lead to $a \parallel_{j+1} b$, (5)\&(7) lead to $b \prec_{j+1} a$, whereas (6)\&(7) lead to $a \prec_{j+1} b$.    
    
    Moreover, $a>i$, since every node with label less than $i$ belongs to $R$. The forward pass therefore reaches $a$ and assigns this forced relation before the construction considers $i$. The relation fixed between $i$ and $b$ would make $i$ a witness to the third situation, which excludes the relation already assigned between $a$ and $b$. The forest axioms would thus fail on $\{a,i,b\}$. Since $a$ was already resolved when $i$ was considered, the situation witnessed by $a$ rules out the  very relation we fixed, a contradiction.

    Thus every outcome allowed at $i$ admits a forest completion. This completes the induction.
\end{proof}

\begin{COR}\label{cor_>=2situations1outcome}
Fix $j>0$ and let $b=j+1$. If, at some point during stage $b$, a node $a\in F_j$ and the new node $b$
satisfy at least two distinct situations among (1)--(7), then exactly one of the three possible relations between $a$ and $b$ is compatible with all the situations they satisfy.
\end{COR}

\begin{proof}
    By Theorem~\ref{thm_admissible}, all situations witnessed for a given pair $a$ and $b$ at any point during the construction admit a common outcome. On the other hand, any two distinct situations among (1)--(7) admit at most one common outcome.

    In particular, any set of simultaneously occurring situations among (1)--(7) is contained in one of the sets $\{1,6,7\}$, $\{2,5,7\}$ or $\{3,4,5,6\}$, corresponding to the outcomes $a\prec_{j+1}b$, $b\prec_{j+1}a$ and $a\parallel_{j+1}b$, respectively.
\end{proof}

\begin{REM} 
    Notice how a single forward pass at step $i$ suffices, even if a node becomes forced after its turn in the pass. As Theorem~\ref{thm_admissible} shows, any choice at step $i$ that is compatible with the witnesses resolved at the beginning of the step but admits no forest completion is ruled out by a node $a>i$ whose relation to $b$ was already forced at that time. The forward pass resolves $a$ before $i$ is considered.
\end{REM}

The following example illustrates how a node resolved during the
forward pass can serve as a witness for the node whose turn it is
to be resolved.

\begin{EX}\label{ex_5thStage}
Suppose that the fourth stage ends with the forest shown in
Figure~\ref{fig_5thStage}(\subref*{fig_start5stage}). We describe
one possible course of the fifth stage.

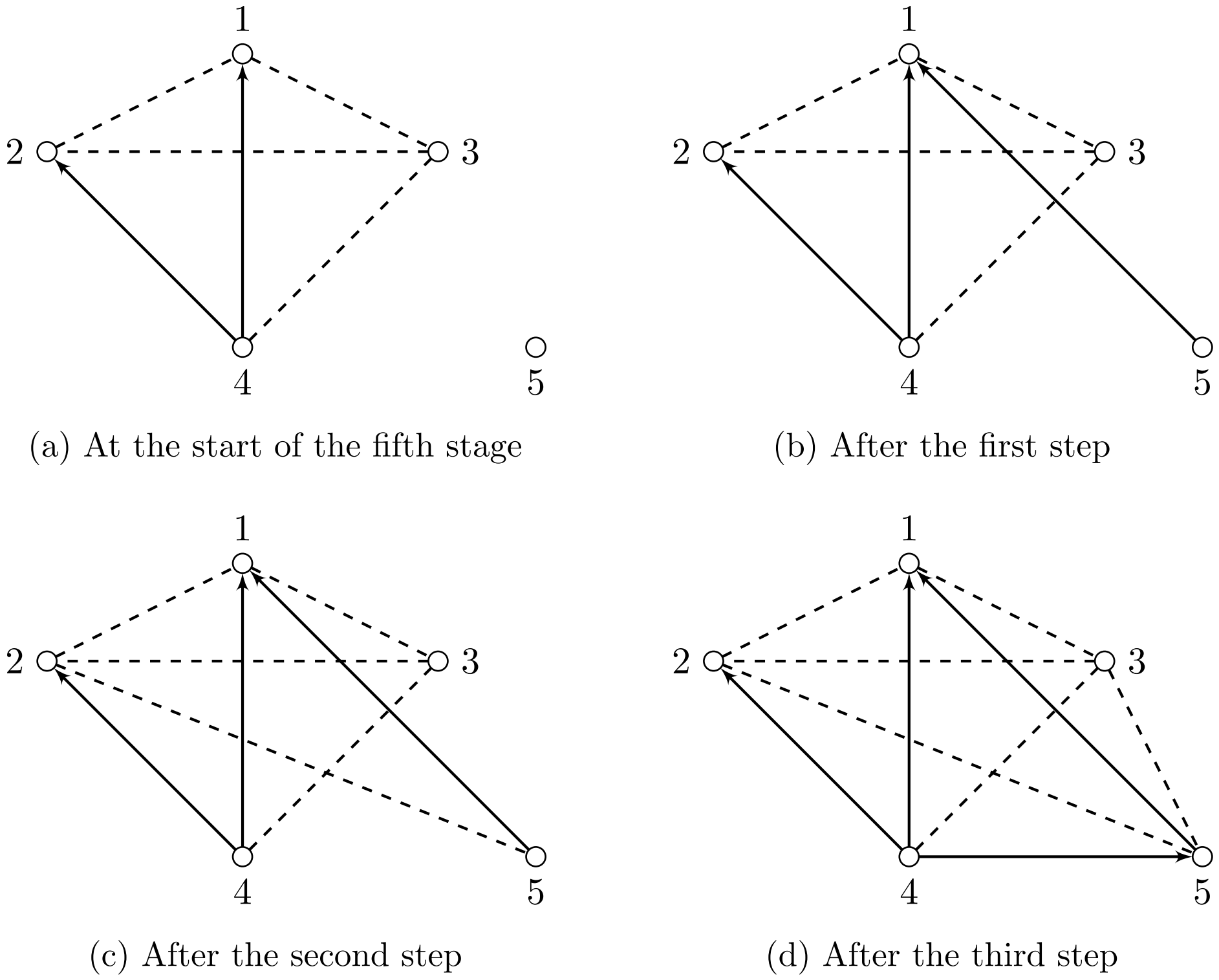
\begin{figure}[h!]
    \centering
    \begin{subfigure}[b]{0.43\textwidth}
        \centering
        \begin{tikzpicture}[baseline={(current bounding box.center)}]
              \SetGraphUnit{1}
              \GraphInit[vstyle=Welsh]
              \renewcommand*{\VertexSmallMinSize}{1pt}
              \SetVertexMath
              \SetVertexLabel
              \tikzset{EdgeStyle/.style = {->,> = latex'}}

              \Vertex[x=0,y=3, Lpos=90,L={1}]{1}
              \Vertex[x=-2,y=2, Lpos=180,L={2}]{2}
              \Vertex[x=2,y=2, Lpos=0,L={3}]{3} 
              \Vertex[x=0,y=0, Lpos=-90,L={4}]{4} 
              \Vertex[x=3,y=0, Lpos=-90,L={5}]{5}

              \Edge (4)(2)
              \Edge (4)(1)
              
              \tikzset{EdgeStyle/.style = {-,> = latex'}}
              \Edge[style={dashed}](4)(3)
              \Edges[style={dashed}](2,1,3,2)
        \end{tikzpicture}
    \caption{At the start of the fifth stage} \label{fig_start5stage}
    \end{subfigure}
    \begin{subfigure}[b]{0.43\textwidth}
        \centering
        \begin{tikzpicture}[baseline={(current bounding box.center)}]
              \SetGraphUnit{1}
              \GraphInit[vstyle=Welsh]
              \renewcommand*{\VertexSmallMinSize}{1pt}
              \SetVertexMath
              \SetVertexLabel
              \tikzset{EdgeStyle/.style = {->,> = latex'}}

              \Vertex[x=0,y=3, Lpos=90,L={1}]{1}
              \Vertex[x=-2,y=2, Lpos=180,L={2}]{2}
              \Vertex[x=2,y=2, Lpos=0,L={3}]{3} 
              \Vertex[x=0,y=0, Lpos=-90,L={4}]{4} 
              \Vertex[x=3,y=0, Lpos=-90,L={5}]{5}

              \Edge (4)(2)
              \Edge (4)(1)
              \Edge (5)(1)
              
              \tikzset{EdgeStyle/.style = {-,> = latex'}}
              \Edge[style={dashed}](4)(3)
              \Edges[style={dashed}](2,1,3,2)
        \end{tikzpicture}
    \caption{After the first step} \label{fig_1step5stage}
    \end{subfigure}

    \bigskip 
    \begin{subfigure}[b]{0.43\textwidth}
        \centering
        \begin{tikzpicture}[baseline={(current bounding box.center)}]
              \SetGraphUnit{1}
              \GraphInit[vstyle=Welsh]
              \renewcommand*{\VertexSmallMinSize}{1pt}
              \SetVertexMath
              \SetVertexLabel
              \tikzset{EdgeStyle/.style = {->,> = latex'}}

              \Vertex[x=0,y=3, Lpos=90,L={1}]{1}
              \Vertex[x=-2,y=2, Lpos=180,L={2}]{2}
              \Vertex[x=2,y=2, Lpos=0,L={3}]{3} 
              \Vertex[x=0,y=0, Lpos=-90,L={4}]{4} 
              \Vertex[x=3,y=0, Lpos=-90,L={5}]{5}

              \Edge (4)(2)
              \Edge (4)(1)
              \Edge (5)(1)
              
              \tikzset{EdgeStyle/.style = {-,> = latex'}}
              \Edge[style={dashed}](4)(3)
              \Edge[style={dashed}](2)(5)
              \Edges[style={dashed}](2,1,3,2)
        \end{tikzpicture}
    \caption{After the second step} \label{fig_2step5stage}
    \end{subfigure}
    \begin{subfigure}[b]{0.43\textwidth}
        \centering
        \begin{tikzpicture}[baseline={(current bounding box.center)}]
              \SetGraphUnit{1}
              \GraphInit[vstyle=Welsh]
              \renewcommand*{\VertexSmallMinSize}{1pt}
              \SetVertexMath
              \SetVertexLabel
              \tikzset{EdgeStyle/.style = {->,> = latex'}}

              \Vertex[x=0,y=3, Lpos=90,L={1}]{1}
              \Vertex[x=-2,y=2, Lpos=180,L={2}]{2}
              \Vertex[x=2,y=2, Lpos=0,L={3}]{3} 
              \Vertex[x=0,y=0, Lpos=-90,L={4}]{4} 
              \Vertex[x=3,y=0, Lpos=-90,L={5}]{5}

              \Edge (4)(2)
              \Edge (4)(1)
              \Edge (5)(1)
              \Edge (4)(5)
              
              \tikzset{EdgeStyle/.style = {-,> = latex'}}
              \Edge[style={dashed}](4)(3)
              \Edge[style={dashed}](2)(5)
              \Edge[style={dashed}](3)(5)
              \Edges[style={dashed}](2,1,3,2)
        \end{tikzpicture}
    \caption{After the third step} \label{fig_3step5stage}
    \end{subfigure}
    \caption{An illustration of the fifth stage of the construction}\label{fig_5thStage}
\end{figure}

At the beginning of the fifth stage, no node of $F_4$ has yet been
resolved, so there are no witnesses. The forward pass at step~$1$
therefore resolves no node, and all three outcomes are available
for the pair $1,5$. Suppose that the random choice gives
$5\prec_5 1$, as shown in
Figure~\ref{fig_5thStage}(\subref*{fig_1step5stage}).

At step~$2$, the forward pass considers $3$ and then $4$.
The only resolved node, $1$, witnesses situation~(5) for the pair
$3,5$ and situation~(7) for the pair $4,5$. Each situation allows
two outcomes, so both nodes remain unresolved. For the pair $2,5$,
node~$1$ witnesses situation~(5), and the construction chooses
between $5\prec_5 2$ and $2\parallel_5 5$. Suppose that the latter
is chosen, as shown in
Figure~\ref{fig_5thStage}(\subref*{fig_2step5stage}).

At step~$3$, the forward pass considers node~$4$. For the pair
$4,5$, node~$2$ witnesses situation~(6) and node~$1$ witnesses
situation~(7). Together these force $4\prec_5 5$. Once $4$ has
been resolved, it witnesses situation~(3) for the pair $3,5$,
while node~$1$ still witnesses situation~(5). By
Corollary~\ref{cor_>=2situations1outcome}, these two situations force
$3\parallel_5 5$, as shown in
Figure~\ref{fig_5thStage}(\subref*{fig_3step5stage}). Thus the nodes
are resolved in the order $1,2,4,3$, and all four relations have
been determined by the end of step~$3$. 

No further decisions are required in the fourth step.
\end{EX}

\subsection*{The algorithm}

We now formalise the procedure illustrated above. We describe, in pseudo-code, how to resolve an $i \in \{1, 2, \dots, j\}$ within the $(j+1)$\textsuperscript{st} stage, where $j>0$. 

At the outset, we define a procedure called \texttt{ForcedDecision}, which takes two elements $a$ and $b$, where $a \in F_{b-1}$, together with a Boolean array called \texttt{resolved}. At the beginning of each stage, \texttt{resolved} is initialised by setting all its entries to \texttt{false}. Throughout the stage, \texttt{resolved[a]} is set to \texttt{true} precisely when the relation between $a$ and $b$ has been determined.

The algorithm first checks whether any of the points with labels greater than $i$ should be resolved in advance within the $i$\textsuperscript{th} step. Only after this, provided that $i$ is still unresolved, does it apply \texttt{ForcedDecision} to $i$ and $j+1$. If $i$ is not resolved by this procedure and exactly one of situations (5)--(7) holds, the choice is restricted to two admissible outcomes, one of which is chosen uniformly at random. If $i$ remains unresolved and none of these situations occurs, all three outcomes remain available, and the algorithm makes a random choice according to the probability distribution induced by the general Droste--Kuske construction~\cite[Section~3.1, pp.~249--250]{DroKus03Random}. Specifically, setting $a=i$ and $b=j+1$ and considering the relation $b\prec_{j+1}a$ first, the probabilities conditional
on the current partial assignment are given by
\[
\Pr(b\prec_{j+1}a)=\frac12,
\qquad
\Pr(a\prec_{j+1}b)=\frac14,
\qquad
\Pr(a\parallel_{j+1}b)=\frac14.
\]
The random choices are implemented using a family of independent random variables $U_{j,i}$, uniformly
distributed on $[0,1]$, one for each step $i$ of stage $j+1$, with the distribution of each choice determined by the current partial assignment. We write $\Pr$ for probabilities with respect to the
underlying probability space of these random variables. The algorithm is probabilistic by default, with determinism arising only when imposed by the constraints. 

\medskip
\begin{lstlisting}

    DEF SituationsHoldingFor(a,b, resolved):
        CREATE array named situation (labelled 1 to 7)
        (*@\textit{\%\% Only nodes $x\neq a$ with resolved[x] = true}@*)
        (*@\textit{are considered as potential witnesses for the pair $a$ and $b$.}@*)
        FOR l=1 to 7 DO
            IF situation (l) holds for a and b THEN
                situation[l] = true
            ELSE 
                situation[l] = false
        RETURN situation

    DEF NumberOfSituationsOccurring(S):
        k = 0
        FOR l = 1 to 7 DO
            IF S[l] THEN
                k ++
        RETURN k

    DEF ForcedDecision(a, b, resolved):
    
        S = SituationsHoldingFor(a,b, resolved)
        k = NumberOfSituationsOccurring(S)
        
        (*@\textit{\%\% By Corollary~\ref{cor_>=2situations1outcome}, if $k\geq 2$, the simultaneous occurrence }@*)
        (*@\textit{of any of the following pairs of situations}@*)
        (*@\textit{determines a unique outcome, }@*)
        (*@\textit{since all $k$ situations are jointly satisfiable.}@*)
        (*@\textit{\%\% Every jointly satisfiable set of situations is contained }@*)
        (*@\textit{in one of the sets $\{1,6,7\}$, $\{2,5,7\}$ or $\{3,4,5,6\}$. Thus, }@*)
        (*@\textit{the final ELSE covers all remaining admissible cases.}@*)
        IF k $\geq$ 2 THEN
            IF (S[1] AND S[6]) OR (S[1] AND S[7]) OR
            (S[6] AND S[7])  THEN 
                choose $a \prec_{j+1} b$
            ELSE IF (S[2] AND S[5]) OR (S[2] AND S[7]) 
            OR (S[5] AND S[7]) THEN
                choose $b \prec_{j+1} a$ 
            ELSE 
                choose $a \parallel_{j+1} b$
                
            resolved[a] = true

        ELSE IF k = 1 THEN
            IF S[1] THEN 
                choose $a \prec_{j+1} b$
                resolved[a] = true
            ELSE IF S[2] THEN 
                choose $b \prec_{j+1} a$
                resolved[a] = true
            ELSE IF (S[3] OR S[4]) THEN
                choose $a \parallel_{j+1} b$
                resolved[a] = true

                
    (*@\textit{\%\% $i$th step of the $(j+1)$st stage of the construction}@*)

   
    (*@\textit{\%\% Make a single forward pass to resolve forced nodes}@*)
    FOR a = i+1 to j DO
        IF resolved[a] == false THEN
            ForcedDecision(a, j+1, resolved)

    (*@\textit{\%\% Resolve i if forced, unless it got resolved}@*)
    (*@\textit{in an earlier forward pass}@*)
    IF resolved[i]== false THEN
        ForcedDecision(i, j+1, resolved)

    (*@\textit{\%\% If $i$ remains unresolved and exactly one of situations (5)--(7) holds,}@*)
    (*@\textit{choose uniformly between the two admissible outcomes; otherwise,}@*)
    (*@\textit{use the original Droste--Kuske distribution.}@*)
    IF resolved[i] == false THEN
        a = i
        b = j+1
        S = SituationsHoldingFor(a,b, resolved)
        IF NumberOfSituationsOccurring(S) == 1 THEN
            IF S[5] THEN
                choose between $b \prec_{j+1} a$ and $a \parallel_{j+1} b$,
                each with probability $\frac12$
                
                resolved[i] = true
                
            ELSE IF S[6] THEN 
                choose between $a \prec_{j+1} b$ and $a \parallel_{j+1} b$,
                each with probability $\frac12$
                
                resolved[i] = true
                
            ELSE IF S[7] THEN
                choose between $a \prec_{j+1} b$ and $b \prec_{j+1} a$,
                each with probability $\frac12$
                
                resolved[i] = true    
                
        ELSE
            choose  $b \prec_{j+1} a$ with probability $\frac12$,
                    $a \prec_{j+1} b$ with probability $\frac14$, 
                    $a \parallel_{j+1} b$ with probability $\frac14$
            
            resolved[i] = true
\end{lstlisting}

\bigskip

The algorithm is based on the restrictions imposed by situations (1)--(7) and the classification of their possible combinations established above. In particular, Corollary~\ref{cor_>=2situations1outcome} justifies the deterministic cases arising from the simultaneous occurrence of distinct situations, while situations (5)--(7), when occurring individually, account for the cases in which the available information restricts, but does not uniquely determine, the choice.

It remains to verify that the procedure yields a valid forest after each stage is completed. This is established by the following corollary.

\begin{COR} \label{cor_endstageForest}
If $\bF_j$ is a forest, then $\bF_{j+1}$ is also a forest, for every $j>0$.
\end{COR}

\begin{proof}
By Theorem~\ref{thm_admissible}, the partial assignment remains admissible throughout the stage. In particular, it admits a forest completion on $F_{j+1}$ at the end of stage $j+1$. By then every node of $F_j$ has been resolved, and hence, since all previously determined relations are retained, every pair
of distinct nodes in $F_{j+1}$ has been assigned exactly one of the three possible relations. Since both $\prec_{j+1}$ and $\parallel_{j+1}$ are irreflexive, this completion is precisely $\bF_{j+1}$. Thus $\bF_{j+1}$ is a forest.
\end{proof}

Finally, after all stages have been completed, we define
\[
\prec \coloneqq \bigcup\limits_{j \in \NN} \prec_j
\qquad\text{and}\qquad
\parallel \coloneqq \bigcup\limits_{j \in \NN} \parallel_j.
\]
The relation $\prec$ defines a strict  forest order on $\NN$,
while $\parallel$ represents its associated incomparability relation.
We denote the resulting structure by
\[
\calF = (\NN,\prec,\parallel).
\]

\begin{THM}
The forest construction algorithm is well-defined.
\end{THM}

\begin{proof}
By Corollary~\ref{cor_endstageForest}, if $\bF_j$ is a forest, then
$\bF_{j+1}$ is also a forest. Hence, by induction, the algorithm produces an
ascending chain of forests
\[
\{\bF_j\}_{j=1}^\infty.
\]
Consequently, the resulting structure
\[
\calF=(\NN,\prec,\parallel)
\]
  is a forest. Thus the forest construction algorithm is
well-defined.
\end{proof}

\section{The Decision Tree \texorpdfstring{$\mathbf{\Delta}$}{Δ}}
\label{sec_dec_tree}

In~\cite{Cam1990Oligomorphic}, Cameron revisits the probabilistic construction of the random graph and gives a precise description of the underlying probability space. Since the edge relation of a graph is symmetric, for each unordered pair of distinct vertices there are only two possibilities: the pair forms an edge or it does not. Thus, points of the corresponding sample space
may be represented by countable sequences of zeros and ones, with the individual choices made independently and with probability $\frac12$. Hodges~\cite{Hod93Mod} suggests viewing these $0$--$1$ sequences as a series of coin tosses. In this view, the measure induced on the product space $2^\omega$ (where $2$ denotes the set $\{0,1\}$ equipped with the discrete topology) assigns measure $2^{-n}$ to each basic set consisting of the $0$--$1$ sequences that extend a fixed finite initial segment of length $n$.

Drawing on the work of Droste and Kuske, as well as~\cite{Cameron1991Age} and~\cite{Hod93Mod}, we proceed to  define the precise probability space in which our construction of the random forest $\calF$ takes place. We think of the points of this space as branches of a specific probabilistic tree. To build this tree, we first fix a list of questions concerning the choices to be made. The answers are then incorporated into the labels of the nodes. Once the tree has been constructed, we retain only those branches of interest and proceed to define the corresponding $\sigma$-field and probability measure.

\subsection*{Question Generation}  
To begin, let $X \coloneqq  \{x_i \mid i \in \NN\}$ be a set, and let $\prec$ be a binary relation symbol (read as ``\emph{is below}''). In the context of forests, we identify $x_i$ with $i$ for every $i \in \NN$. We form a countable list of questions $(q_k)_{k \in \omega}$, each of the form ``$x_i \prec x_j$?'', for some $i,j \in \NN$ with $i \not= j$, asking whether $x_i$ is below $x_j$. The order of these questions is determined by the natural enumeration of unordered pairs: each pair $\{x_{l_1}, x_{l_2}\}$, with ${l_1}>{l_2}$, gives rise to two consecutive questions, namely $x_{l_1} \prec x_{l_2}?$ and $x_{l_2}\prec x_{l_1}?$. These questions determine our supporting binary tree. Thus,
\[(q_k)_{k \in \omega} = (x_2 \prec x_1?, x_1 \prec x_2?, x_3 \prec x_1?, x_1 \prec x_3?, x_3\prec x_2?, x_2 \prec x_3?, x_4 \prec x_1?, \ldots).\]

\subsection*{Building the Binary Tree \texorpdfstring{$\mathbf{\Delta'}$}{Δ'}}

Next, we build a binary tree $\mathbf{\Delta'}$ inductively. The root of $\mathbf{\Delta'}$ is assigned the label $\emptyset$. Assuming that the tree has been constructed up to level $k \geq 0$, we define the  $(k+1)$\textsuperscript{st} level as follows. Each node $Q$ at level $k$ has two children: the left child is labelled $Q \cup \{x_i \prec x_j\}$, and the right child is labelled $Q \cup \{\neg(x_i \prec x_j)\}$, where $q_k$ is the question $x_i \prec x_j?$. Thus, moving from level $k$ to level $k+1$ amounts to answering the question $q_k$ with either yes or no. 

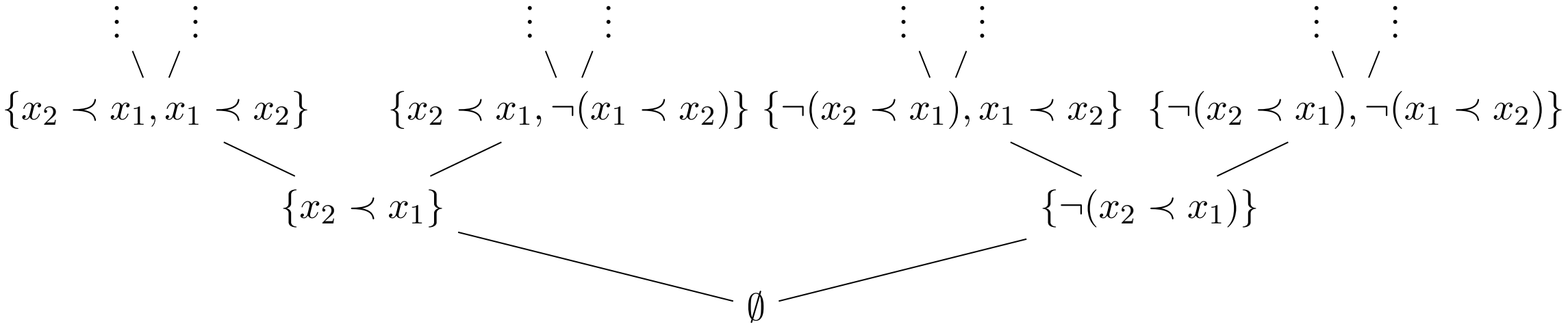
\begin{figure}[h!]
    \centering
    \scalebox{0.95}{\begin{tikzpicture}
        [level distance=10mm,
        level 1/.style={sibling distance=80mm},
        level 2/.style={sibling distance=42mm},
        level 3/.style={sibling distance=8mm}]
        \node  {$\emptyset$} [grow'=up]
        child {node {$\{x_2 \prec x_1\}$}
        child {node {$\{x_2 \prec x_1, x_1 \prec x_2\}$}
        child {node {$\vdots$}}
        child {node {$\vdots$}}
              }
        child {node {$\{x_2 \prec x_1, \neg(x_1 \prec x_2)\}$}
        child {node {$\vdots$}}
        child {node {$\vdots$}}
        }
        }
        child {node {$\{\neg(x_2 \prec x_1)\}$}
        child {node {$\{\neg(x_2 \prec x_1), x_1 \prec x_2\}$}
        child {node {$\vdots$}}
        child {node {$\vdots$}}
        }
        child {node {$\{\neg(x_2 \prec x_1), \neg(x_1 \prec x_2)\}$}
        child {node {$\vdots$}}
        child {node {$\vdots$}}
        }
        };
    \end{tikzpicture}}
    
    \caption{The supporting decision tree, \ie $\mathbf{\Delta'}$}
    \label{fig_SupDecTree}
\end{figure}

Simply put, $\mathbf{\Delta'}$ is a binary decision tree whose nodes at the $k$\textsuperscript{th} level carry the answers to the first $k$ questions, for $k \in \omega$ (see Figure~\ref{fig_SupDecTree}). Different nodes at the same level carry different sets of answers. The entire $k$\textsuperscript{th} level covers all possible combinations of answers to the questions $q_0, q_1, \dots, q_{k-1}$. 

Since distinct nodes carry distinct labels, we shall henceforth identify each node with its label.

Before assigning transition probabilities, we note a bijective correspondence between the branches of $\mathbf{\Delta'}$ and irreflexive $\{\prec\}$-structures on $X$. Namely, for any branch $B$ of $\mathbf{\Delta'}$, the following set defines a Robinson diagram:
\[\bigcup B \cup \{\neg(x_i \prec x_i) \mid i \in \NN\} \cup \{(x_i \dot= x_i) \mid i \in \NN\} \cup \{\neg(x_i \dot= x_j) \mid i \not= j; i,j \in \NN\},\]
which describes a unique irreflexive $\{\prec\}$-structure on $X$. More specifically, a branch $B$ determines a $\{\prec\}$-structure $(X, \prec_B)$, where \[\prec_B \coloneqq  \{(x_i, x_j) \in X \times X \mid (x_i \prec x_j) \in \bigcup B\}.\] Conversely, any irreflexive $\{\prec\}$-structure $\bX \coloneqq  (X, \prec_\bX)$ on $X$ determines a unique branch $B_\bX$ of $\mathbf{\Delta'}$, consisting of precisely those nodes whose labels are satisfied by $\bX$.

\subsection*{The Decision Tree and Its Topology}
\begin{figure}[h!]
    \centering
    \scalebox{0.88}{\begin{tikzpicture}
        [level distance=11mm,
        level 1/.style={sibling distance=90mm},
        level 2/.style={sibling distance=55mm},
        level 3/.style={sibling distance=28mm},
        level 4/.style={sibling distance=10mm},
        level 5/.style={sibling distance=10mm}]
        \node{$\emptyset$}[grow'=up]
        child{node{$\{x_2 \prec x_1\}$}   
            child{node{$\{x_2 \prec x_1, \neg(x_1 \prec x_2)\}$} 
                child{node{$\{\dots, x_3 \prec x_1\}$}
                    child{node{$\{\dots, \neg(x_1 \prec x_3)\}$}
                        child{node{$\vdots$}}
                        child{node{$\vdots$}}
                        }
                    }
                child{node{$\{\dots, \neg(x_3 \prec x_1)\}$}
                    child{node{$\vdots$}}
                    child{node{$\vdots$}}}
                }
        }
        child{node{$\{\neg(x_2 \prec x_1)\}$}    
            child{node{$\{\neg(x_2 \prec x_1), x_1 \prec x_2\}$} 
                child{node{$\{\dots, x_3 \prec x_1\}$}
                    child{node{$\{\dots, \neg(x_1 \prec x_3)\}$}
                        child{node{$\vdots$}}}
                    }
                child{node{$\{\dots, \neg(x_3 \prec x_1)\}$}
                    child{node{$\vdots$}}
                    child{node{$\vdots$}}
                    }
                }
            child{node{$\{\neg(x_2 \prec x_1), \neg(x_1 \prec x_2)\}$}
                child{node{$\{\dots, x_3 \prec x_1\}$}
                     child{node{$\{\dots, \neg(x_1 \prec x_3)\}$}
                        child{node{$\vdots$}}
                        child{node{$\vdots$}}}}
                child{node{$\{\dots, \neg(x_3 \prec x_1)\}$}
                    child{node{$\vdots$}}
                    child{node{$\vdots$}}}}
        };
    \end{tikzpicture}}
    
    \caption{The decision tree, \ie $\mathbf{\Delta}$}
    \label{fig_PartDecTree}
\end{figure}
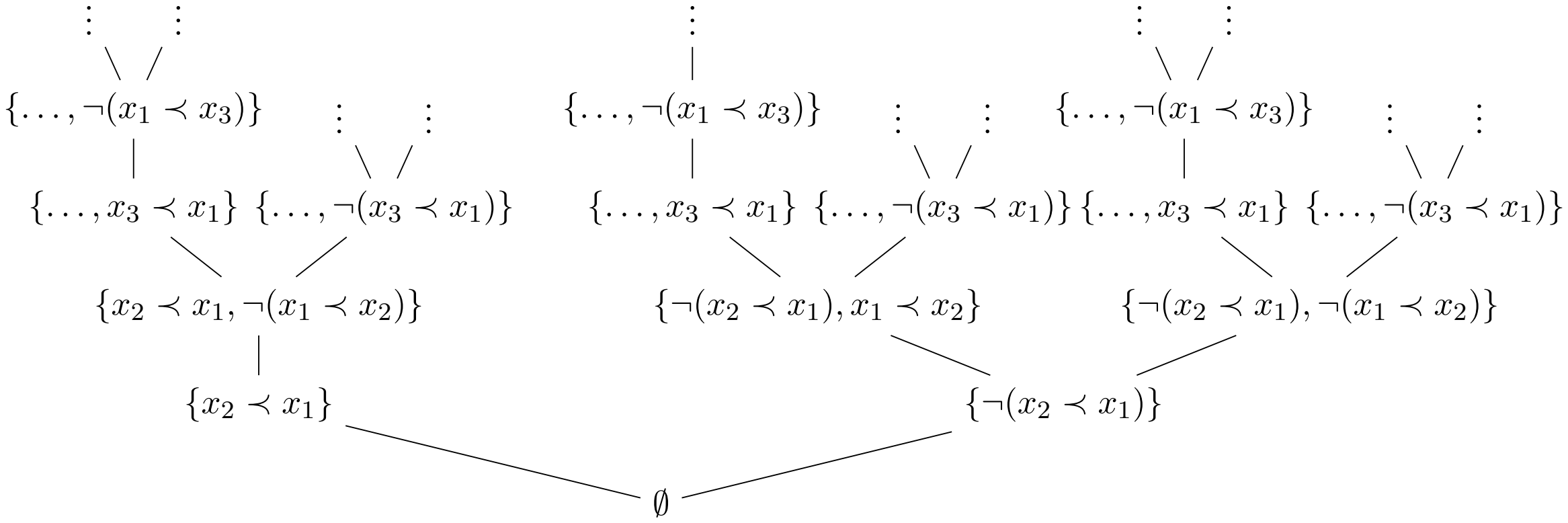

Let $\mathbf{\Delta}=(\Delta,<_{\mathbf{\Delta}})$ be the subtree of
$\mathbf{\Delta'}$ consisting of those nodes whose labels are
satisfied by some forest on $X$. The order $<_{\mathbf{\Delta}}$ is simply strict set inclusion. We call $\mathbf{\Delta}$ the
\emph{decision tree} (see Figure~\ref{fig_PartDecTree}). 

Every node of $\mathbf{\Delta}$ has either one or two children, since any forest satisfying its label also satisfies the label of exactly one of its children in $\mathbf{\Delta'}$. Consequently, every branch of $\mathbf{\Delta}$ is infinite.

Its branches correspond precisely to forests on $X$. Indeed, any violation of a forest axiom involves only finitely many points and would therefore already be witnessed in some finite initial segment of the branch.

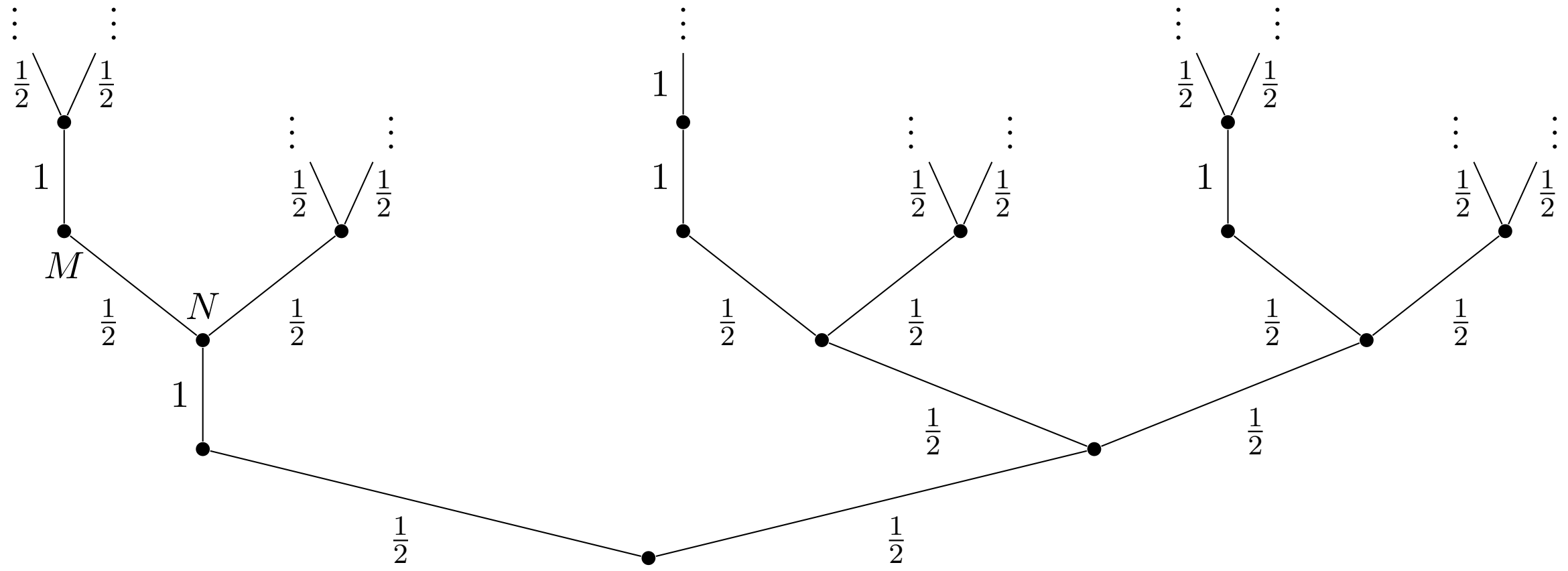
\begin{figure}[h!]
    \centering
    \resizebox{\textwidth}{!}{%
        \begin{tikzpicture}
            [level distance=11mm,
            level 1/.style={sibling distance=90mm},
            level 2/.style={sibling distance=55mm},
            level 3/.style={sibling distance=28mm},
            level 4/.style={sibling distance=10mm},
            level 5/.style={sibling distance=10mm}]
            \node[end]{}[grow'=up]
            child{node[end]{}   
                child{node[end, label=$N$]{} 
                    child{node[end, label= below : $M$]{}
                        child{node[end]{}
                            child{node{$\vdots$} edge from parent node[left] {$\frac{1}{2}$}}
                            child{node{$\vdots$} edge from parent node[right] {$\frac{1}{2}$}
                            } edge from parent node[left] {$1$}
                            } edge from parent node[below left] {$\frac{1}{2}$}}      
                    child{node[end]{}
                        child{node{$\vdots$} edge from parent node[left] {$\frac{1}{2}$}} 
                        child{node{$\vdots$} edge from parent node[right] {$\frac{1}{2}$}}
                        edge from parent node[below right] {$\frac{1}{2}$}}
                        edge from parent node[left] {$1$}
                    } edge from parent node[below left] {$\frac{1}{2}$}
            }
            child{node[end]{}    
                child{node[end]{} 
                    child{node[end]{}
                        child{node[end]{}
                            child{node{$\vdots$} edge from parent node[left] {$1$}}
                            edge from parent node[left] {$1$}
                            } edge from parent node[below left] {$\frac{1}{2}$}
                        } 
                    child{node[end]{}
                        child{node{$\vdots$} edge from parent node[left] {$\frac{1}{2}$}}
                        child{node{$\vdots$} edge from parent node[right] {$\frac{1}{2}$}}
                        edge from parent node[below right] {$\frac{1}{2}$}
                        } edge from parent node[below left] {$\frac{1}{2}$}
                    }
                child{node[end]{}
                    child{node[end]{}
                         child{node[end]{}
                            child{node{$\vdots$} edge from parent node[left] {$\frac{1}{2}$}}
                            child{node{$\vdots$} edge from parent node[right] {$\frac{1}{2}$}} edge from parent node[left] {$1$}}
                            edge from parent node[below left] {$\frac{1}{2}$}}
                    child{node[end]{}
                        child{node{$\vdots$} edge from parent node[left] {$\frac{1}{2}$}}
                        child{node{$\vdots$} edge from parent node[right] {$\frac{1}{2}$}}
                        edge from parent node[below right] {$\frac{1}{2}$}}
                        edge from parent node[below right] {$\frac{1}{2}$}}
                        edge from parent node[below right] {$\frac{1}{2}$}
            };
        \end{tikzpicture}%
    }    
    \caption{Transition probabilities on $\mathbf{\Delta}$}
    \label{fig_ProbDistrTree}
\end{figure}

For a child $M$ of a node $N \in \Delta$, let $p(M,N)$ denote the transition
probability from $N$ to $M$. We set $p(M,N)=1$ if $M$ is the
only child of $N$, and $p(M,N)=\frac12$ if $N$ has two children. This assignment of transition probabilities is illustrated in Figure~\ref{fig_ProbDistrTree}.

We now aim to define an adequate probability space. The sample space $\Omega$ consists of all the branches of $\mathbf{\Delta}$. Consider sets of the form \[E_M \coloneqq  \{B \in \Omega \mid M \in B\},\] where $M \in \Delta$. These sets, which we call \emph{cylinders}, form a basis of a topology $\calO$ on $\Omega$.

As the branch space of a finitely branching tree, $(\Omega, \calO)$ is compact, and all cylinders are clopen in $\Omega$.

Let $\calA$ be the field of sets generated by the cylinders. Since the
cylinders form a countable basis for $\calO$, every open set is a
countable union of cylinders, and hence $\sigma(\calA)$ is the Borel
$\sigma$-field of $(\Omega,\calO)$.

\subsection*{Construction of the Measure \texorpdfstring{$\mu$}{mu}}
We now construct the probability measure on $(\Omega,\sigma(\calA))$
from the transition probabilities on $\mathbf{\Delta}$ by applying
the Ionescu--Tulcea theorem~\cite[Theorem~8.24]{Kal21Found}.

\begin{THM}\label{thm_unique_measure_mu}
There exists a unique probability measure $\mu$ on
$(\Omega,\sigma(\calA))$ such that $\mu(E_\emptyset)=1$ and, for every
child $M$ of a node $N$ in $\mathbf{\Delta}$,
\[
    \mu(E_M)=p(M,N)\,\mu(E_N).
\]
\end{THM}

\begin{proof}
For each $k\in\omega$, let $\Delta_k$ be the set of nodes of
$\mathbf{\Delta}$ at level $k$, equipped with its power-set $\sigma$-field.
Define a probability kernel $K_k$ from $\Delta_k$ to $\Delta_{k+1}$ by
\[
    K_k(N,\{M\}):=
    \begin{cases}
        p(M,N), & \text{if $M$ is a child of $N$},\\
        0, & \text{otherwise},
    \end{cases}
\]
for $N\in\Delta_k$ and $M\in\Delta_{k+1}$.
Since each level is finite and the transition probabilities from any node to its children sum to $1$, the assignment
\[
    K_k(N,A):=\sum_{M\in A}K_k(N,\{M\}),
    \qquad A\subseteq\Delta_{k+1},
\]
defines a probability measure on $\Delta_{k+1}$ for each $N\in\Delta_k$.

Starting with the unique probability measure on $\Delta_0=\{\emptyset\}$,
the Ionescu--Tulcea theorem yields a probability measure $\nu$ on
$\prod_{k\in\omega}\Delta_k$, equipped with its product $\sigma$-field,
such that, for every $n\in\omega$ and every sequence
$M_0,\dots,M_n$ with $M_k\in\Delta_k$,
\[
    \nu\left(\{(N_k)_{k\in\omega}\mid
        N_i=M_i\text{ for }0\leq i\leq n\}\right)
    =\prod_{i=0}^{n-1}K_i(M_i,\{M_{i+1}\}),
\]
where $M_0=\emptyset$ and the empty product is $1$.

For each $k\in\omega$, the event that $N_{k+1}$ is a child of $N_k$
has $\nu$-measure $1$, since every other transition has probability
$0$. Consequently, being the intersection of countably
many measurable sets of $\nu$-measure $1$, the set
of sequences
\[
    D:=\{(N_k)_{k\in\omega}\mid
        N_{k+1}\text{ is a child of }N_k
        \text{ for every }k\in\omega\}
\]
also has $\nu$-measure $1$. Such sequences correspond bijectively to
branches of $\mathbf{\Delta}$, by taking the unique node of the branch
at each level. Under this identification, the restriction of the
product $\sigma$-field to $D$ coincides with
$\sigma(\calA)$: a cylinder
specifying a finite initial segment of a sequence restricts either
to the empty set or to a cylinder $E_M$, and each $E_M$ arises in
this way. Thus the restriction of $\nu$ to $D$ induces a probability
measure $\mu$ on $(\Omega,\sigma(\calA))$.

For any node $M$ at level $n$, let
$\emptyset=M_0<_{\mathbf{\Delta}}\dots<_{\mathbf{\Delta}}M_n=M$
be the sequence of nodes along the path from the root to $M$. By the
above formula,
\[
    \mu(E_M)=\prod_{i=1}^{n}p(M_i,M_{i-1}).
\]
In particular, $\mu(E_\emptyset)=1$ and $\mu(E_M)=p(M,N)\,\mu(E_N)$
whenever $M$ is a child of $N$.

Finally, these identities uniquely determine the measure of every cylinder. Since the family of cylinders together with the empty set is closed under finite intersections and generates $\sigma(\calA)$, the probability measure $\mu$ is uniquely determined by its values on the cylinders.
\end{proof}

Note that every cylinder has positive measure. In particular, for every
$M\in\Delta\setminus\{\emptyset\}$ with parent $N$, we have
\[
    \mu(E_M\mid E_N)=\frac{\mu(E_M)}{\mu(E_N)}=p(M,N).
\]

It remains to establish that the probability measure $\mu$ thus constructed coincides with the probability distribution induced by the forest construction algorithm.

\begin{THM}\label{thm_alg_induces_mu}
Under the identification of forests on $\NN$ with branches of $\mathbf{\Delta}$, the probability distribution induced by the forest construction algorithm coincides with $\mu$.
\end{THM}

\begin{proof}
Since membership of $\calF$ in any given cylinder is determined by finitely many random choices, and since the cylinders generate $\sigma(\calA)$, the algorithm induces a probability measure on $(\Omega,\sigma(\calA))$.

By the uniqueness assertion of Theorem~\ref{thm_unique_measure_mu}, it suffices to show that, for every $M\in\Delta$,
\[
    \Pr[\calF\in E_M]=\mu(E_M).
\]

We proceed by induction on the level of $M$ in $\mathbf{\Delta}$. Clearly, the equality holds for $M=\emptyset$. Now, let $M$ be a child of $N$ and assume that $\Pr[\calF \in E_N] = \mu(E_N)$. Since $E_M \subseteq E_N$ and $\mu(E_N)>0$, we have
\[
    \Pr[\calF \in E_M]
    = \Pr[\calF \in E_M \mid \calF \in E_N]\cdot\mu(E_N).
\]
Thus, by Theorem~\ref{thm_unique_measure_mu}, it suffices
to show that
\[
    \Pr[\calF \in E_M \mid \calF \in E_N] = p(M,N).
\]

The question answered in passing from $N$ to $M$ is one of the two successive questions
$x_b\prec x_i?$ and $x_i\prec x_b?$, where $b=j+1$ and $i\in F_j$. Fixing the answers to all questions preceding these two amounts to fixing the forest $\bF_j$ and the relations between $b$ and the points $1,\dots,i-1$. Since the forward passes are deterministic, these data also uniquely determine the state of the algorithm immediately before any random choice at step $i$. Moreover, any random choice at this step is made using $U_{j,i}$, which is independent of the random variables used at preceding steps. Since each forced decision is a necessary consequence of the relations determined thus far, all forced decisions made prior to the choice of the relation between $i$ and $b$ are implied by these data and therefore do not alter the set of possible forest completions on $F_{j+1}$.

Let $\mathrm{Adm}$ denote the set of relations between $i$ and $b$ that admit such a completion. By the necessity of the restrictions imposed by situations (1)--(7), every relation in $\mathrm{Adm}$ is permitted by the algorithm. Conversely, by Theorem~\ref{thm_admissible}, every choice permitted by the algorithm admits a forest completion on $F_{j+1}$. Since every forest on $F_{j+1}$ can be extended to a forest on $\NN$ by adjoining isolated nodes, the algorithm and $\mathbf{\Delta}$ admit precisely the same outcomes.

If $|\mathrm{Adm}|=3$, the two successive questions assign probabilities $\frac12$, $\frac14$ and $\frac14$ to the outcomes $b\prec_{j+1}i$, $i\prec_{j+1}b$ and $i\parallel_{j+1}b$, respectively. If $|\mathrm{Adm}|=2$, each admissible outcome receives probability $\frac12$. Finally, if $|\mathrm{Adm}|=1$ (as is necessarily the case if $i$ has already been resolved during an earlier forward pass), the sole admissible outcome receives probability $1$.

In each case, these probabilities coincide with those prescribed by the algorithm, and hence so do the conditional probabilities of the individual answers to the two successive questions. It follows that
\[
    \Pr[\calF \in E_M \mid \calF \in E_N] = p(M,N),
\]
which completes the induction.
\end{proof}

\section{The Connection Between \texorpdfstring{$\mathbf{\Delta}$}{Δ}
and Cameron's Tree of an Age}

In Section~\ref{sec_dec_tree}, we described the probability space of our construction using the decision tree $\mathbf{\Delta}$. Cameron similarly associates a tree with an age~\cite[Section~6, p.~57]{Cameron1991Age}. For the age of finite forests, its nodes encode labelled finite forests, and its branches encode forests on $\NN$. We now compare this tree with $\mathbf{\Delta}$. 

Let\[T \coloneqq  \{\bF = (F, \prec_\bF) \mid \bF \mbox{ is a finite forest and } F = \{1, 2, \dots, n\} \mbox{ for some } n \in \NN \}.\]
Ordered by the proper substructure relation,  $T$ forms a rooted tree $\bT \coloneqq  (T, <_{\bT})$, whose root is the singleton forest $(\{1\}, \emptyset)$. We refer to this tree as Cameron's tree of an age, with the sole modification that we omit the empty structure, which serves as the root in Cameron's original construction~\cite{Cameron1991Age}.

Let $\Omega_\bT$ denote the set of all branches of $\bT$. For each node $\bF \in T$, define \[e_\bF := \{b \in \Omega_\bT \mid \bF \in b\}.\] We refer to $e_\bF$ as the \emph{basic open set} determined by $\bF$; the collection $\{e_\bF \mid \bF \in T\}$ forms a basis for a topology $\calO_\bT$ on $\Omega_\bT$.

There exists an order embedding $\iota$ of $\bT$ into $\mathbf{\Delta}$ that records the complete finite description of the relation $\prec_\bF$ on the underlying set of each finite forest. More precisely,
\begin{align*}
    \iota \colon \bF \mapsto &\{x_i \prec x_j \mid i \prec_\bF j;\; i \not=j; \;i,j \in \{1,2, \dots, |F|\}\}\; \cup\\
    &\{\neg(x_i \prec x_j) \mid i\nprec_\bF j;\;i \not=j; \;i,j \in \{1,2, \dots, |F|\}\}.
\end{align*} We call the label $\iota(\bF)$ the \emph{complete description} of $\bF$.

Recall that $Q \subseteq P$ is \emph{cofinal} in a poset $(P, <)$ if for every element $a \in P$ there exists an element $b \in Q$ such that $a \leq b$.

\begin{OBS}\label{obs_cofinal}
$\iota(\bT)$ is cofinal in $\mathbf{\Delta}$. 
\end{OBS}

Indeed, every $M\in\Delta$ can be extended to the complete description of a finite forest on $\{1,2,\dots,n\}$ for some sufficiently large $n\in\NN$.

As illustrated in Example~\ref{ex_F1&2}, the embedding $\iota$ is not surjective and need not preserve the parent-child relationship. Nevertheless, it induces a homeomorphism between the branch spaces of $\bT$ and $\mathbf{\Delta}$, as we show in Proposition~\ref{prop_homeo}.

\begin{EX}\label{ex_F1&2}
Let $\bG_1 \coloneqq  (\{1,2\}, \{(1,2)\})$ and $\bG_2 \coloneqq  (\{1,2,3\}, \{(1, 2)\})$ be two finite forests, \ie, nodes of $\bT$. Clearly, $\bG_1$ is the parent of $\bG_2$. However, $\iota(\bG_1)$ is not 
the parent of $\iota(\bG_2)$ in $\mathbf{\Delta}$. 

To illustrate, we have:  \[\iota(\bG_1) = \{x_1 \prec x_2, \neg (x_2 \prec x_1)\}\] and \[\iota(\bG_2) = \iota(\bG_1) \cup \{\neg(x_1 \prec x_3), \neg (x_3 \prec x_1), \neg(x_2 \prec x_3), \neg (x_3 \prec x_2)\}.\] 
As a result, $\iota(\bG_2)$ lies four levels above $\iota(\bG_1)$ in $\mathbf{\Delta}$. In particular, the parent of $\iota(\bG_2)$ does not lie in $\iota(\bT)$, so $\iota$ is not surjective.
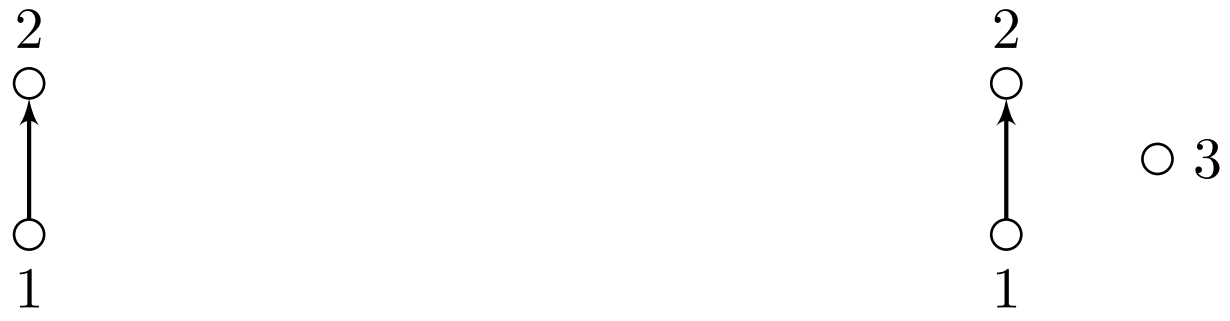
\begin{figure}[!h]
    \centering
    \begin{subfigure}[b]{0.45\textwidth}
        \centering
        \begin{tikzpicture}[baseline={(current bounding box.center)}]
              \SetGraphUnit{1}
              \GraphInit[vstyle=Welsh]
              \renewcommand*{\VertexSmallMinSize}{1pt}
              \SetVertexMath
              \SetVertexLabel
              \tikzset{EdgeStyle/.style = {->,> = latex'}}

              \Vertex[x=0,y=0,Lpos=-90,L={1}]{a}
              \Vertex[x=0,y=1, Lpos=90,L={2}]{b}

              \Edge (a)(b)
        \end{tikzpicture}
    
    \end{subfigure}
    \begin{subfigure}[b]{0.45\textwidth}
        \centering
        \begin{tikzpicture}[baseline={(current bounding box.center)}]
              \SetGraphUnit{1}
              \GraphInit[vstyle=Welsh]
              \renewcommand*{\VertexSmallMinSize}{1pt}
              \SetVertexMath
              \SetVertexLabel
              \tikzset{EdgeStyle/.style = {->,> = latex'}}

              \Vertex[x=0,y=0,Lpos=-90,L={1}]{a}
              \Vertex[x=0,y=1, Lpos=90,L={2}]{b}
              \Vertex[x=1,y=0.5, Lpos=0,L={3}]{c}

              \Edge (a)(b)
        \end{tikzpicture}
    
    \end{subfigure}
      
   \caption{Forests $\bG_1$ and $\bG_2$}
    \label{fig_F1&2}
\end{figure}
\end{EX}

\begin{PROP}\label{prop_homeo}
The embedding $\iota$ induces a homeomorphism $\hat{\iota}$ from $(\Omega_\bT, \calO_\bT)$ to $(\Omega, \calO)$. 
\end{PROP}
\begin{proof} 
    Let $b\in\Omega_\bT$, and let $\bX_b=\bigcup b$ be the structure determined by $b$. The image $\iota(b)$ is the chain of complete finite descriptions of the restrictions of $\bX_b$ to $\{1,2,\dots,n\}$, for $n\in\NN$. Since this chain contains nodes at arbitrarily high levels of $\mathbf{\Delta}$, it is contained in a unique branch $B\in\Omega$. We define
    \[
        \hat{\iota}(b)\coloneqq B.
    \]

    Conversely, every branch $B$ of $\mathbf{\Delta}$ determines a forest $\bX_B$ on $\NN$, whose
    restrictions to $\{1,2,\dots,n\}$, for $n\in\NN$, form a branch of $\bT$. Thus, $\hat{\iota}$ is a bijection between $\Omega_\bT$ and $\Omega$. 

    For every $\bF \in T$, we have 
    \[\hat{\iota} (e_\bF) = \{\hat{\iota}(b) \mid  \bF \in b \} = \{B \in \Omega \mid \iota(\bF) \in B\} = E_{\iota(\bF)} \in \calO.\] 
    Thus, $\hat{\iota}$ maps basic open sets to basic open sets and hence is open.

    Now let $M \in \Delta$. Choose $n\in\NN$ sufficiently large that every variable occurring in $M$
    belongs to $\{x_1,x_2,\dots,x_n\}$. Let $\bG_1,\bG_2,\dots,\bG_k$ be all forests on $\{1,2,\dots,n\}$ satisfying $M$, under the identification of $x_i$ with $i$. Then
    \[
        E_M=E_{\iota(\bG_1)}\dotcup
        E_{\iota(\bG_2)}\dotcup\dots\dotcup
        E_{\iota(\bG_k)}.
    \]
    Consequently,
    \[
        \hat{\iota}^{-1}(E_M)
        =e_{\bG_1}\cup e_{\bG_2}\cup\dots\cup e_{\bG_k}
        \in\calO_\bT.
    \]
    Since the cylinders form a basis for $\calO$, it follows that $\hat{\iota}$ is continuous.

    Being a continuous open bijection, $\hat{\iota}$ is a homeomorphism.
\end{proof}

Proposition~\ref{prop_homeo} shows that the branch spaces of $\bT$ and $\mathbf{\Delta}$ are homeomorphic. Consequently, their Borel $\sigma$-fields are isomorphic under $\hat{\iota}$. Thus, from a topological and measurable-space perspective, the two constructions yield the same underlying space. The associated probability measures, however, differ, as we explain below.

\begin{figure}[h!]
    \centering
\begin{tikzpicture}
    [level distance=15mm,
    level 1/.style={sibling distance=40mm},
    level 2/.style={sibling distance=7mm}]

    \node[end] (B) {}[grow'=up]
        child{node[end] (C){}
            child{node[end] (F){}}
            child{node[end]{}}
            child{node[end]{}}
            child{node[end]{}}
            child{node[end]{}}
        }
        child{node[end] (D){}
            child{node[end]{}}
            child{node[end]{}}
            child{node[end]{}}
            child{node[end]{}}
            child{node[end]{}}
        }
        child{node[end] (E){}
            child{node[end]{}}
            child{node[end]{}}
            child{node[end]{}}
            child{node[end]{}}
            child{node[end]{}}
            child{node[end]{}}
        };
        \node[left=0.4cm of C] (X) {\scalebox{0.75}{\begin{tikzpicture}
        
              \SetGraphUnit{1}
              \GraphInit[vstyle=Welsh]
              \renewcommand*{\VertexSmallMinSize}{1pt}
              \SetVertexMath
              \SetVertexLabel
              \tikzset{EdgeStyle/.style = {->,> = latex'}}

              \Vertex[x=0,y=0, Lpos=-90,L={1}]{a}
              \Vertex[x=0,y=1, Lpos=90,L={2}]{b}

              \Edge (a)(b)            
        \end{tikzpicture}}};
        \node[right=0.4cm of D] (Y) {\scalebox{0.75}{\begin{tikzpicture}
              \SetGraphUnit{1}
              \GraphInit[vstyle=Welsh]
              \renewcommand*{\VertexSmallMinSize}{1pt}
              \SetVertexMath
              \SetVertexLabel
              \tikzset{EdgeStyle/.style = {->,> = latex'}}

              \Vertex[x=0,y=0, Lpos=-90,L={2}]{a}
              \Vertex[x=0,y=1, Lpos=90,L={1}]{b}

              \Edge (a)(b)            
        \end{tikzpicture}}};
        \node[right=0.25cm of E] (Z) {\scalebox{0.75}{\begin{tikzpicture}
              \SetGraphUnit{1}
              \GraphInit[vstyle=Welsh]
              \renewcommand*{\VertexSmallMinSize}{1pt}
              \SetVertexMath
              \SetVertexLabel
              \tikzset{EdgeStyle/.style = {->,> = latex'}}

              \Vertex[x=0,y=0, Lpos=-90,L={1}]{a}
              \Vertex[x=1,y=0, Lpos=-90,L={2}]{b}
           
        \end{tikzpicture}}};
        \node[below left=0.1cm of B] {\scalebox{0.75}{\begin{tikzpicture}
              \SetGraphUnit{1}
              \GraphInit[vstyle=Welsh]
              \renewcommand*{\VertexSmallMinSize}{1pt}
              \SetVertexMath
              \SetVertexLabel
              \tikzset{EdgeStyle/.style = {-,> = latex'}}

              \Vertex[x=0,y=0, Lpos=-90,L={1}]{a}          
        \end{tikzpicture}}};

    \node[left=1cm of F] (3) {$\{1,2,3\}$};
    \node[below=1cm of 3] (2) {$\{1,2\}$};
    \node[below=0.5cm of 2] (1) {$\{1\}$};
\end{tikzpicture}
    
    \caption{The first three levels of Cameron's tree for the age of finite forests}
    \label{fig_Cameron'sTree}
\end{figure}
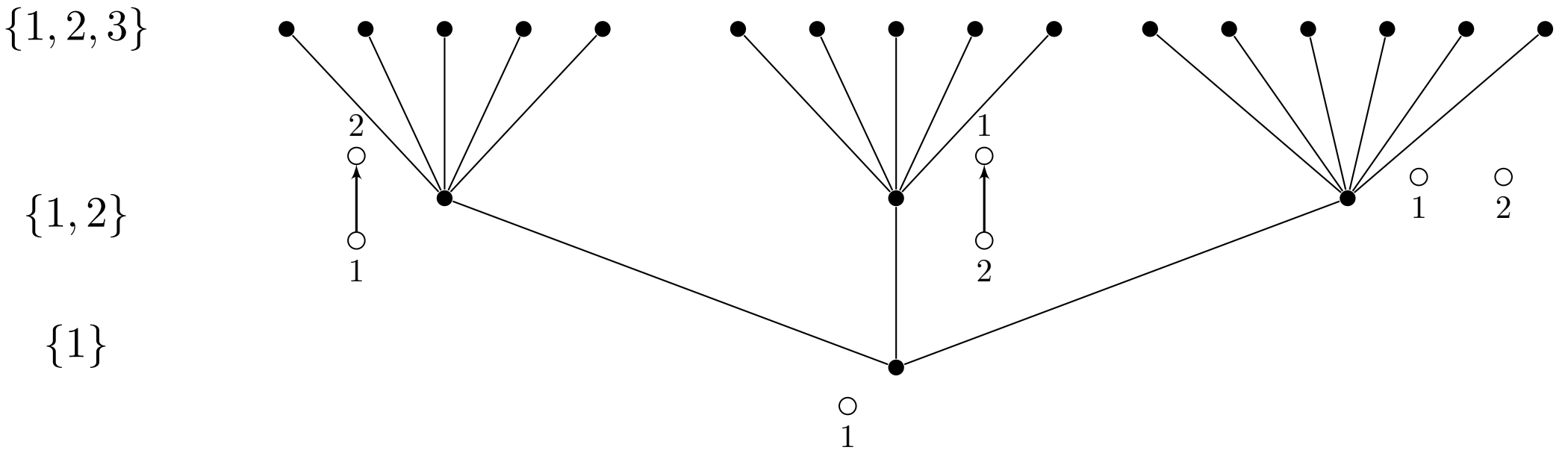

\begin{REM}
    In~\cite[Section~8, pp.~59--60]{Cameron1991Age}, Cameron first assigns a positive real value $m(\bF)$ to each node $\bF$ of his tree (whose root is the empty structure), requiring that $m(\bF)$ be equal to the sum of the values assigned to its immediate successors.  He then suggests normalising by setting $m(\emptyset)\coloneqq  1$ and distributing the mass of each node equally among its children, thereby obtaining a probability measure. However, this construction need not satisfy Cameron's desired invariance condition $m(\bF)=m(\bF')$ whenever $\bF$ and $\bF'$ are isomorphic. He therefore proposes, where possible, interpreting probability in terms of limiting frequencies. This differs from the approach adopted here.
\end{REM}

The measure obtained by distributing mass equally among the children of each node already differs from $\mu$ on the forests on $\{1,2\}$. Under the former, the event that $2\prec 1$ has probability $\frac13$, whereas under $\mu$ the corresponding event that $x_2\prec x_1$ has probability $\frac12$. Thus, the homeomorphism $\hat{\iota}$ does not preserve these measures.

 \section{Properties of the Random Forest}\label{sec_prop}

 We now investigate the properties of the random forest $\calF$ produced by the forest construction algorithm. 

 Throughout this section, we identify the elementary outcomes of our probability space, namely the infinite branches of $\mathbf{\Delta}$, with the forests on $\NN$ they uniquely determine, as established in Section~\ref{sec_dec_tree}.
 
\begin{THM}\label{thm:main}
The random forest $\calF=(\NN,\prec,\parallel)$ satisfies,
with probability $1$, all of the following conditions.
\begin{enumerate}
    \item \textup{(No minimal element)}
    For any $x\in\NN$, there exists $z\in\NN$ such that $z\prec x$.

    \item \textup{(No maximal element)}
    For any $x\in\NN$, there exists $y\in\NN$ such that $x\prec y$.

    \item \textup{(Connectedness)}
    For all $x,y\in\NN$ with $x\parallel y$, there exists $z\in\NN$ such that $z\prec x,y$.

    \item \textup{(No meets)}
    For all $x,y,z\in\NN$ with $z\prec x,y$ and $x\parallel y$, there exists $w\in\NN$ such that
    $z\prec w\prec x,y$.

    \item \textup{(Branching is dense)}
    For all $x,y\in\NN$ with $x\prec y$, there exists $w\in\NN$ such that $x\prec w$ and $w\parallel y$.

    \item \textup{(Cuts are not realised)}
    For all $x,y\in\NN$ with $x\parallel y$, there exists $w\in\NN$ with $w\prec y$ and $w\parallel x$.

    \item \textup{(Binary branching)}
    For all pairwise incomparable $x,y,z\in\NN$, there is $w\in\NN$ that lies below exactly two of $x,y,z$.
\end{enumerate}
In particular, $\calF$ is a dense binary branching tree.
\end{THM}

    Note that conditions (v) and (vii) together constitute \emph{the binary branching property} in the sense of \cite{BBWPP}, upon reversing the order. Condition (v) ensures the abundance of branching, whereas condition (vii) captures its binary nature.

\begin{proof}
    By (iii), $\calF$ is a tree. To see that $\calF$ is dense, let $x\prec y$. By (v), there exists $w$ such that $x\prec w$ and $w\parallel y$. Applying (iv) to $w,y,x$, we obtain a node $z$ such that $x\prec z\prec y,w$. 
    
    \smallskip
    We prove (iv) in detail and then explain how the argument can be adapted to establish the remaining conditions.
    \smallskip
    
    \noindent\textbf{Proof of (iv).} There are only countably many triples of indices, so it suffices to fix $x,y,z\in\NN$ and show that the event
    \[
     G_{x,y,z}:=\{\bF\in\Omega\mid
    z\prec_\bF x,y;\ x\parallel_\bF y;\
    \text{and no }w\in\NN
    \text{ satisfies }z\prec_\bF w\prec_\bF x,y\}
    \]
    has probability $0$. 
    
    Put $m:=\max\{x,y,z\}$ and fix a stage $b>m$. Suppose that $z\prec_m x,y$ and $x\parallel_m y$; otherwise, there is nothing
    to prove. Since the relations between $x$, $y$ and $z$ are fixed from stage $m$ onwards, we have  $z\prec_{b-1} x,y$ and $x\parallel_{b-1} y$. Suppose further that $\bF_{b-1}$ is given.
    
    Let $\bF_b^*$ be the extension of $\bF_{b-1}$ to $\{1,\dots,b\}$ obtained by inserting $b$ immediately above $z$:
    \begin{itemize}
    \item $u\prec_{\bF_b^*}b$ for every $u\preceq_{b-1} z$;
    \item $b\prec_{\bF_b^*}u$ for every $u$ with $z\prec_{b-1}u$;
    \item $b\parallel_{\bF_b^*}u$ for every other $u\in\{1,\dots,b-1\}$.
    \end{itemize}
    Then $\bF_b^*$ is a forest, with $z\prec_{\bF_b^*}b\prec_{\bF_b^*}x,y$.
    
    We claim that
    \[
    \Pr\bigl(z\prec_b b\prec_b x,y\bigm|\bF_{b-1}\bigr)\geqslant 4^{-m}.
    \]
    Indeed, the relations between $b$ and each of $x$, $y$ and $z$ are determined by the end of step $m$ of stage $b$, since every node is resolved at its own step at the latest.
    
    Suppose that all relations determined so far at stage $b$ agree with $\bF_b^*$. Since $\bF_b^*$ is a forest
    completion of the current partial assignment, every restriction imposed by situations (1)--(7) is satisfied by $\bF_b^*$. Hence, every forced decision agrees with $\bF_b^*$, while each random choice selects the relation prescribed by $\bF_b^*$ with conditional probability at least $\frac14$. 

    The random variables governing these choices are independent of those used at preceding steps and stages. Since at most $m$ random choices are made during steps $1,\dots,m$, the probability that all relations determined by the end of step $m$ agree with $\bF_b^*$ is at least $4^{-m}$, conditional on $\bF_{b-1}$. In particular, the claimed bound follows.
    
    The bound $\varepsilon:=4^{-m}$ depends neither on $b$ nor on $\bF_{b-1}$. For $n>m$, let
    \[
        E_n:=\{\bF\in\Omega\mid z\prec_\bF n\prec_\bF x,y\}.
    \]
    Since the initial conditions and the occurrence of $E_{m+1}^c,\dots,E_{b-1}^c$ are determined by $\bF_{b-1}$, the uniform conditional probability bound also holds when conditioning on these events. Hence, by the chain rule for conditional probabilities, for every $n>m$ we have
    \[\Pr\bigl(z\prec_m x,y,\ x\parallel_m y,\ \text{and}\ E^c_{m+1}\cap\dots\cap E^c_n\bigr)\leqslant(1-\varepsilon)^{n-m}\xrightarrow[n\to\infty]{}0.\]
    Consequently, $\Pr(G_{x,y,z})=0$. Taking the countable union over all triples $(x,y,z)\in\NN^3$ completes the proof of (iv).
    
    \smallskip
    
    For the \textbf{proof of (i)}, fix $x \in \NN$ and a stage  $b>x$, and let
    \[
        G_x:=\{\bF\in\Omega\mid \text{there is no }w\in\NN \text{ such that }w\prec_\bF x\}.
    \]
    Let $\bF_b^*$ be the extension of $\bF_{b-1}$ to $\{1,\dots,b\}$
    obtained by inserting $b$ immediately below $x$:
    \begin{itemize}
      \item $u\prec_{\bF_b^*} b$ for every $u\prec_{b-1} x$;
      \item $b\prec_{\bF_b^*} u$ for every $u$ with $x\preceq_{b-1} u$;
      \item $b\parallel_{\bF_b^*} u$ for every other $u\in\{1,\dots,b-1\}$.
    \end{itemize}
    Then $\bF_b^*$ is a forest, with $b\prec_{\bF_b^*}x$.
    Arguing as in the proof of (iv), we obtain
    \[
        \Pr(b\prec_b x\mid\bF_{b-1})\geqslant 4^{-x},
    \]
    and consequently $\Pr(G_x)=0$.
    Taking the countable union over all $x\in\NN$
    establishes (i).

    \smallskip
    The \textbf{proof of (ii)} is analogous, with $\bF_b^*$
    obtained by inserting $b$ immediately above $x$,
    as in the proof of (iv).
    
    \smallskip    
    For the \textbf{proof of (iii)}, fix $x,y\in\NN$, put $m:=\max\{x,y\}$ and fix a stage $b>m$. Let
    \[
         G_{x,y}:=\{\bF\in\Omega\mid x\parallel_\bF y\text{ and there is no }z\in\NN\text{ such that }z\prec_\bF x,y\}.
    \]
    Suppose that $x\parallel_{b-1}y$. Let $r_x$ and $r_y$ be the least elements of ${\downarrow}x\cup\{x\}$ and
    ${\downarrow}y\cup\{y\}$ in $\bF_{b-1}$, respectively, and let
    $\bF_b^*$ be the extension of $\bF_{b-1}$ to $\{1,\dots,b\}$ obtained
    by inserting $b$ below $r_x$ and $r_y$:
    \begin{itemize}
      \item $b\prec_{\bF_b^*} u$ for every $u$ with $r_x\preceq_{b-1} u$ or
            $r_y\preceq_{b-1} u$;
      \item $b\parallel_{\bF_b^*} u$ for every other $u\in\{1,\dots,b-1\}$.
    \end{itemize}
    Then $\bF_b^*$ is a forest, with $b\prec_{\bF_b^*}x,y$.
    Arguing as in the proof of (iv), we obtain
    \[
        \Pr(b\prec_b x,y\mid\bF_{b-1})\geqslant 4^{-m},
    \]
    and consequently $\Pr(G_{x,y})=0$.
    Taking the countable union over all pairs
    $(x,y)\in\NN^2$ establishes (iii).
    
    \smallskip    
    For the \textbf{proof of (v)}, fix $x,y\in\NN$, put $m:=\max\{x,y\}$ and fix a stage $b>m$. Let
    \[
    G_{x,y}:=\{\bF\in\Omega\mid x\prec_\bF y\text{ and there is no } w\in\NN\text{ such that }x\prec_\bF w     \text{ and }w\parallel_\bF y\}.
    \]
    Suppose that $x\prec_{b-1} y$, and let $\bF_b^*$ be the extension of
    $\bF_{b-1}$ to $\{1,\dots,b\}$ obtained by adding $b$ as a new end node
    directly above $x$:
    \begin{itemize}
      \item $u\prec_{\bF_b^*} b$ for every $u$ with $u\preceq_{b-1} x$;
      \item $b\parallel_{\bF_b^*} u$ for every other $u\in\{1,\dots,b-1\}$.
    \end{itemize}
    Then $\bF_b^*$ is a forest, with $x\prec_{\bF_b^*}b$ and $b\parallel_{\bF_b^*}y$. Arguing as in the proof of (iv), we obtain
    \[
        \Pr(x\prec_b b,\ b\parallel_b y
        \mid\bF_{b-1})\geqslant 4^{-m},
    \]
    and consequently $\Pr(G_{x,y})=0$. Taking the countable union over all pairs $(x,y)\in\NN^2$ establishes (v).

    \smallskip
    For the \textbf{proof of (vi)}, fix $x,y\in\NN$, put $m:=\max\{x,y\}$ and fix a stage $b>m$.
    Let
    \[
        G_{x,y}:=\{\bF\in\Omega\mid x\parallel_\bF y;\ \text{and there is no }w\in\NN \text{ such that }w\prec_\bF y \text{ and }w\parallel_\bF x\}.
    \]
    Suppose that $x\parallel_{b-1}y$, and let $\bF_b^*$ be as in the proof of (i), with $b$ inserted immediately below $y$. Then $b\prec_{\bF_b^*}y$ and $b\parallel_{\bF_b^*}x$. Arguing as in the proof of (iv), we obtain
    \[
        \Pr(b\prec_b y,\ b\parallel_b x
        \mid\bF_{b-1})\geqslant 4^{-m},
    \]
    and consequently $\Pr(G_{x,y})=0$. Taking the countable union over all pairs $(x,y)\in\NN^2$ establishes (vi).

    \smallskip    
    For the \textbf{proof of (vii)}, fix $x,y,z\in\NN$, put $m:=\max\{x,y,z\}$ and fix a stage $b>m$. Let
    \[
    \begin{aligned}
        G_{x,y,z}:=\{\bF\in\Omega\mid {}&
        x,y,z\text{ are pairwise incomparable in }\bF;\\
        &\quad \text{and no }w\in\NN\text{ lies below exactly two of }x,y,z\text{ in }\bF\}.
    \end{aligned}
\]
    Suppose that $x,y,z$ are pairwise incomparable in $\bF_{b-1}$ and that no node of $\bF_{b-1}$ lies below exactly two of them, as otherwise there is nothing to prove.

    Let $K$ be the set of nodes of $\bF_{b-1}$ below all three of $x,y,z$. By assumption, we have
    \[
        K=\downarrow\!x\cap\downarrow\!y
         =\downarrow\!x\cap\downarrow\!z
         =\downarrow\!y\cap\downarrow\!z,
    \]
    where the predecessor sets are taken in $\bF_{b-1}$. Let $x'$ and $y'$ be the least elements of
    \[
        (\downarrow\!x\cup\{x\})\setminus K
        \qquad\text{and}\qquad
        (\downarrow\!y\cup\{y\})\setminus K,
    \]
    respectively. Since $K$ is downward closed, we have $\downarrow\!x'=\downarrow\!y'=K$.
    
    Let $\bF_b^*$ be the extension of $\bF_{b-1}$ to $\{1,\dots,b\}$ obtained by inserting $b$ above $K$ and below $x'$ and $y'$:
    \begin{itemize}
        \item $u\prec_{\bF_b^*}b$ for every $u\in K$;
        \item $b\prec_{\bF_b^*}u$ for every $u$ with
        $x'\preceq_{b-1}u$ or $y'\preceq_{b-1}u$;
        \item $b\parallel_{\bF_b^*}u$ for every other
        $u\in F_{b-1}$.
    \end{itemize}
    Since $\downarrow\!x'=\downarrow\!y'=K$, the resulting structure $\bF_b^*$ is a forest. Moreover, $b\prec_{\bF_b^*}x,y$ and $b\parallel_{\bF_b^*}z$.
    
    Arguing as in the proof of (iv), we obtain
    \[
        \Pr(b\prec_b x,y,\ b\parallel_b z
        \mid\bF_{b-1})\geqslant 4^{-m}.
    \]
    However, unlike in (iv), the assumption that no node of $\bF_{b-1}$ lies below exactly two of $x,y,z$ is not determined by $\bF_m$ alone.
    
    For $n>m$, let
    \[
        E_n:=\{\bF\in\Omega\mid n\text{ lies below exactly two of }x,y,z \text{ in }\bF\}.
    \] 
    If no node of $\bF_m$ lies below exactly two of them and $E_{m+1}^c\cap\dots\cap E_{b-1}^c$ occurs, then the same holds for $\bF_{b-1}$.

    Since the initial conditions and the occurrence of $E_{m+1}^c,\dots,E_{b-1}^c$ are determined by $\bF_{b-1}$, the uniform conditional probability bound $\Pr(E_b\mid\bF_{b-1})\geqslant 4^{-m}$ also holds when conditioning on these events. Hence, by the chain rule for conditional probabilities,
    \begin{multline*}
        \Pr\bigl(x,y,z\text{ are pairwise incomparable in }\bF_m,\ \\
        \text{no node of }\bF_m\text{ lies below exactly two of them, and }E_{m+1}^c\cap\dots\cap E_n^c\bigr)\\
        \leqslant (1-4^{-m})^{n-m}\xrightarrow[n\to\infty]{}0.
    \end{multline*}
    Consequently, $\Pr(G_{x,y,z})=0$. Taking the countable union over all triples $(x,y,z)\in\NN^3$ establishes (vii).    
\end{proof}

\begin{COR}\label{cor:unique}
There exists, up to isomorphism, a unique countably infinite dense binary branching tree satisfying conditions (i)--(vii) of Theorem~\ref{thm:main}. With probability~$1$, the random forest $\calF$ is isomorphic to this tree. In other words, the measure $\mu$ is concentrated on a single isomorphism class.
\end{COR}

\begin{proof} Existence follows from Theorem~\ref{thm:main}, since every event of probability~$1$ is nonempty. By Theorem~\ref{thm:main}, $\calF$ satisfies conditions (i)--(vii) with probability $1$. It therefore suffices to establish that any two countably infinite trees satisfying these conditions are isomorphic. 

Upon reversing the order, any such tree becomes a countable, dense, unbounded, nice, binary branching semilinear order without joins, in the terminology of Bodirsky et al.~\cite{BBWPP}. The desired conclusion now follows from
\cite[Proposition~3.4]{BBWPP}.

The same conclusion can also be deduced from the work of Droste~\cite[Theorem~4.4]{Droste} and
Droste--Holland--Macpherson~\cite[Proposition~2.7]{DHM}.
\end{proof}

\begin{COR}\label{cor:universal}
With probability $1$, the random forest $\calF$ is universal for the class $\F$ of all finite forests.
\end{COR}

\begin{proof}
Let $\bA\in\F$ be a nonempty forest with $n$ nodes. Without loss of generality, assume that $A=\{1,\dots,n\}$, and let $M\in\Delta$ be the node corresponding to its complete description.

Since $\mu(E_M)>0$ and, by Corollary~\ref{cor:unique}, the measure $\mu$ is concentrated on a single isomorphism class, the cylinder $E_M$ contains a branch corresponding to a forest belonging to this isomorphism class. By the definition of $E_M$, the forest $\bA$ embeds into that forest, and hence into every forest belonging to the isomorphism class.

Since $\bA$ was arbitrary, the claim follows.
\end{proof}

\begin{COR}\label{cor:reductHH}
With probability $1$, the $\{\prec\}$-reduct $(\NN,\prec)$ of the random forest $\calF$ is ho\-mo\-mor\-phi\-sm-homogeneous.
\end{COR}

\begin{proof}
By Theorem~\ref{thm:main}, $\calF$ is almost surely a dense tree without minimal or maximal elements. 

By~\cite[Proposition~10]{CamLoc10Posets}, a countable tree $(P,<)$ without a least element is homomorphism-homogeneous provided that, for every finite $Q\subseteq P$, the set $\downarrow\!Q$ has no maximal elements.
It therefore suffices to show that $\downarrow\!Q$ has no maximal elements for every finite nonempty $Q\subseteq\NN$, the case $Q=\emptyset$ being covered by~(ii).

Let $z\in\downarrow\!Q$ and fix $q_0\in Q$. For each $q\in Q$, there exists a node $w_q$ such that $z\prec w_q\prec q_0,q$, by~(iv) if $q_0\parallel q$ and by density otherwise. Since all the nodes $w_q$ lie below $q_0$, they form a finite chain. Its least element $w$ satisfies $z\prec w$ and $w\in\downarrow\!Q$. Thus, $\downarrow\!Q$ has no maximal elements.
\end{proof}

We now turn to the random forest $\calF=(\NN,\prec,\parallel)$ itself. Adapting the definition of Bodirsky et al.~\cite{BBWPP} to our order convention, we define a ternary relation $C$ on $\NN$ by
\[
   C(z;x,y) \iff x\parallel y \land
    \exists u\,(u\prec x \land u\prec y \land u\parallel z).
\]
Note that $C$ is definable by a positive existential formula in the signature $\rho$. It follows from condition~(vii) of Theorem~\ref{thm:main} and the forest property that, almost surely, for every three-element antichain $\{x,y,z\}$ of $\calF$, exactly one of the following holds:
\[
    C(z;x,y),\qquad C(y;x,z),\qquad C(x;y,z).
\]

\begin{PROP}\label{prop:notHH}
With probability $1$, the random forest $\calF=(\NN,\prec,\parallel)$ is neither homogeneous nor homomorphism-homogeneous.
\end{PROP}

\begin{proof}
By universality, $\calF$ almost surely contains a three-element antichain $\{x,y,z\}$. By the preceding observation, we may assume, without loss of generality, that $C(z;x,y)$ holds.

The map fixing $x$ and interchanging $y$ and $z$ is an automorphism of the substructure induced by $\{x,y,z\}$.
However, it does not preserve $C$, since $C(z;x,y)$ holds whereas $C(y;x,z)$ does not. As $C$ is definable by a positive existential formula in the signature $\rho$, it is preserved by every endomorphism of $\calF$. Hence the above map extends to no endomorphism of $\calF$ and, in particular, to no automorphism.
\end{proof}

Since $\parallel$ is  quantifier-free definable from $\prec$, the forest $\calF$ and its $\{\prec\}$-reduct have the same automorphisms and the same isomorphisms between finite substructures. The failure of homogeneity can therefore also be deduced from the observation of Bodirsky et al.~\cite{BBWPP} that the corresponding semilinear order is not homogeneous.

Thus, unlike its $\{\prec\}$-reduct (Corollary~\ref{cor:reductHH}), the random forest $\calF$ is almost surely not homomorphism-homogeneous. Homogeneity can, however, be recovered by expanding the $\{\prec\}$-reduct by the ternary relation $C$.

\begin{COR}\label{cor:C_homogeneous}
With probability $1$, the structure $(\NN,\prec,C)$ is homogeneous and $\omega$-categorical. In particular, its age has the amalgamation property.
\end{COR}

\begin{proof}
By the proof of Corollary~\ref{cor:unique}, the tree $(\NN,\prec)$ is almost surely isomorphic to the order dual of the semilinear order considered by Bodirsky et al.~\cite{BBWPP}. By the definition of $C$, any such isomorphism is also an isomorphism between the corresponding expansions by $C$. It follows from \cite[Proposition~3.4]{BBWPP} that
$(\NN,\prec,C)$ is homogeneous.

Since $(\NN,\prec,C)$ is countable and homogeneous in a finite relational signature, it is $\omega$-categorical. Moreover, its age has the amalgamation property.
\end{proof}

\begin{REM}[Relation to the Droste--Kuske theorem]
Although our forest construction algorithm follows the probabilistic scheme of Droste and Kuske (see Theorem~\ref{thm_alg_induces_mu}), their main result~\cite[Theorem~6, p.~250]{DroKus03Random} is not directly applicable, since the class $\F$ of finite forests lacks the amalgamation property.

One might seek to circumvent this difficulty by considering the homogeneous expansion $(\NN,\prec,C)$ of
Corollary~\ref{cor:C_homogeneous}. Indeed, applied to the class of countable structures whose finite substructures belong to the age of $(\NN,\prec,C)$, the Droste--Kuske construction with a natural enumeration almost surely produces a structure isomorphic to $(\NN,\prec,C)$.

However, this construction determines both the order and the relation $C$ at each stage, whereas in our construction the restriction of $C$ to $\{1,\dots,n\}$ need not be determined by $\bF_n$. For instance, if $\bF_3$ is an antichain, any of the three instances $C(1;2,3)$, $C(2;1,3)$ and $C(3;1,2)$ can be realised at the next stage by placing the fourth node below exactly two of the first three nodes. Thus, there is no immediate reason for the two constructions to induce the same probability measure on forests. Consequently, the almost sure uniqueness of the isomorphism type established in Theorem~\ref{thm:main} and Corollary~\ref{cor:unique} does not follow from the
Droste--Kuske theorem alone.
\end{REM}

The following two examples illustrate how the probabilities of particular configurations arising during the construction
depend on the finite forest constructed at the preceding stage.

\begin{EX}
    Suppose that at the end of stage $4$ of the forest construction algorithm, we obtain $\bF_4$ as depicted in Figure~\ref{fig_F4ex}.
    \begin{figure}[h!]
        \centering\begin{tikzpicture}[baseline={(current bounding box.center)}]
              \SetGraphUnit{1}
              \GraphInit[vstyle=Welsh]
              \renewcommand*{\VertexSmallMinSize}{1pt}
              \SetVertexMath
              \SetVertexLabel
              \tikzset{EdgeStyle/.style = {->,> = latex'}}

              \Vertex[x=-0.5,y=0,Lpos=90,L={1}]{1}
              \Vertex[x=1,y=0.5, Lpos=90,L={2}]{2}
              \Vertex[x=2.5,y=0, Lpos=90,L={3}]{3}
              \Vertex[x=1,y=-2,Lpos=-90,L={4}]{4}

              \Edge (4)(1)

              \tikzset{EdgeStyle/.style = {-,> = latex'}}
              \Edge[style={dashed}](4)(2)
              \Edge[style={dashed}](4)(3)
              \Edges[style={dashed}](1,2,3,1)
        \end{tikzpicture} 
        \caption{An example of $\bF_4$}
        \label{fig_F4ex}
    \end{figure}
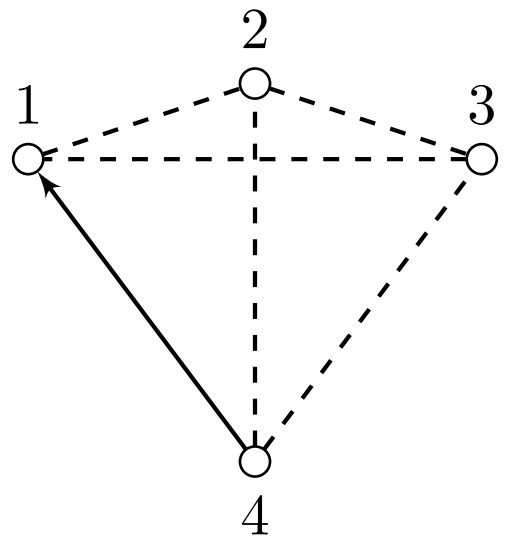
    We illustrate how the probability that node $6$ is the first node below $4$ that is incomparable to both $2$ and $3$ depends on the outcome of stage $5$.
    
    Consider the two possible realisations of $\bF_5$ induced by the first five nodes in Figures~\ref{fig_6below4A} and~\ref{fig_6below4B}, respectively.

    In the first case, to obtain the desired placement of node $6$, the nodes of $F_5$ are resolved in the order $1,2,5,3,4$, yielding the conditional probability
    \[
        \frac12\cdot\frac12\cdot 1\cdot 1\cdot\frac12
        =\frac18.
    \]
    In the second case, the order of resolution is $1,2,3,5,4$, and the corresponding conditional probability is
    \[
        \frac12\cdot\frac12\cdot\frac12\cdot 1\cdot\frac12
        =\frac1{16}.
    \] 
    \begin{figure}[h!]
        \centering
        \begin{subfigure}[b]{0.45\textwidth}   
        \centering
            \begin{tikzpicture}[baseline={(current bounding box.center)}]
              \SetGraphUnit{1}
              \GraphInit[vstyle=Welsh]
              \renewcommand*{\VertexSmallMinSize}{1pt}
              \SetVertexMath
              \SetVertexLabel
              \tikzset{EdgeStyle/.style = {->,> = latex'}}

              \Vertex[x=-0.5,y=0,Lpos=90,L={1}]{1}
              \Vertex[x=1,y=0.5, Lpos=90,L={2}]{2}
              \Vertex[x=2.5,y=0, Lpos=90,L={3}]{3}
              \Vertex[x=1,y=-2,Lpos=-90,L={4}]{4}
              \Vertex[x=-1,y=-1, Lpos=180,L={5}]{5}
              \Vertex[x=3,y=-1, Lpos=-90,L={6}]{6}

              \Edge (4)(1)
              \Edge (5)(1)
              \Edge (6)(1)
              \Edge (5)(2)
              \Edge (5)(4)
              \Edge (6)(4)
              \Edge (5)(6)

              \tikzset{EdgeStyle/.style = {-,> = latex'}}
              \Edge[style={dashed}](4)(2)
              \Edge[style={dashed}](4)(3)
              \Edge[style={dashed}](5)(3)
              \Edge[style={dashed}](6)(2)
              \Edge[style={dashed}](6)(3)
              \Edges[style={dashed}](1,2,3,1)
        \end{tikzpicture} \caption{}\label{fig_6below4A}
        \end{subfigure}
        \begin{subfigure}[b]{0.45\textwidth}   
        \centering
            \begin{tikzpicture}[baseline={(current bounding box.center)}]
              \SetGraphUnit{1}
              \GraphInit[vstyle=Welsh]
              \renewcommand*{\VertexSmallMinSize}{1pt}
              \SetVertexMath
              \SetVertexLabel
              \tikzset{EdgeStyle/.style = {->,> = latex'}}

              \Vertex[x=-0.5,y=0,Lpos=90,L={1}]{1}
              \Vertex[x=1,y=0.5, Lpos=90,L={2}]{2}
              \Vertex[x=2.5,y=0, Lpos=90,L={3}]{3}
              \Vertex[x=1,y=-2,Lpos=-90,L={4}]{4}
              \Vertex[x=-1,y=-1, Lpos=180,L={5}]{5}
              \Vertex[x=3,y=-1, Lpos=-90,L={6}]{6}

              \Edge (4)(1)
              \Edge (5)(1)
              \Edge (6)(1)
              \Edge (5)(3)
              \Edge (5)(4)
              \Edge (6)(4)
              \Edge (5)(6)

              \tikzset{EdgeStyle/.style = {-,> = latex'}}
              \Edge[style={dashed}](4)(2)
              \Edge[style={dashed}](4)(3)
              \Edge[style={dashed}](5)(2)
              \Edge[style={dashed}](6)(2)
              \Edge[style={dashed}](6)(3)
              \Edges[style={dashed}](1,2,3,1)
        \end{tikzpicture} \caption{}\label{fig_6below4B}
        \end{subfigure}
        
        \caption{Two possible placements of node $6$ below $4$ and incomparable to both $2$ and $3$}
        \label{fig_6below4ex}
    \end{figure}
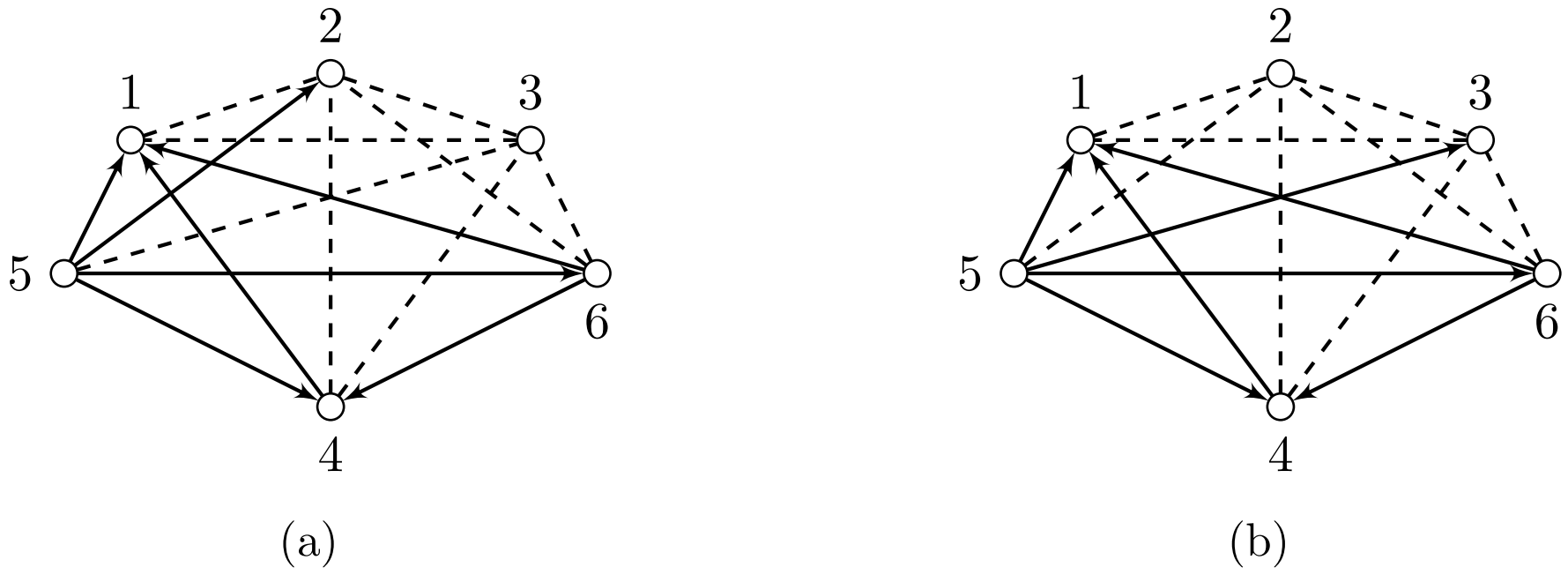

    In both cases, no node of $\bF_5$ lies below $4$ and is incomparable to both $2$ and $3$. Thus, node $6$ is indeed the first node satisfying the desired conditions in each of the depicted configurations.
    
    This example shows that the conditional probability, given $\bF_{k-1}$, that node $k$ is placed below $4$ and is incomparable to both $2$ and $3$ depends on the structure of $\bF_{k-1}$.
\end{EX}

\begin{EX}
    We now consider another example illustrating how the outcome of an intermediate stage may affect not only the probability of a particular placement but also its admissibility. Starting from $\bF_4$ as depicted in Figure~\ref{fig_F4ex2}, we examine the probability that node $6$ is placed above $4$ and below both $1$ and $2$.
    \begin{figure}[h!]
        \centering\begin{tikzpicture}[baseline={(current bounding box.center)}]
              \SetGraphUnit{1}
              \GraphInit[vstyle=Welsh]
              \renewcommand*{\VertexSmallMinSize}{1pt}
              \SetVertexMath
              \SetVertexLabel
              \tikzset{EdgeStyle/.style = {->,> = latex'}}

              \Vertex[x=-0.5,y=0,Lpos=90,L={1}]{1}
              \Vertex[x=1,y=0.5, Lpos=90,L={2}]{2}
              \Vertex[x=2.5,y=0, Lpos=90,L={3}]{3}
              \Vertex[x=1,y=-2,Lpos=-90,L={4}]{4}

              \Edge (4)(1)
              \Edge (4)(2)
              \Edge (4)(3)

              \tikzset{EdgeStyle/.style = {-,> = latex'}}
              \Edges[style={dashed}](1,2,3,1)
        \end{tikzpicture} 
        \caption{$\bF_4$}
        \label{fig_F4ex2}
    \end{figure}                

    Suppose first that we additionally require node $6$ to lie below $3$. Consider the two possible realisations of $\bF_5$ induced by the first five nodes in Figures~\ref{fig_6below12above4A} and~\ref{fig_6below12above4B}, respectively.
    
    In both cases, to obtain the desired configuration, the nodes of $F_5$ are resolved in the same order, namely $1,2,5,3,4$. However, the consequences of resolving node $5$ before node $3$ differ.
    
    In the first case, resolving $5$ before $3$ forces $6\prec 3$. In the second case, both $6\prec 3$ and $6\parallel 3$ remain admissible, and each is chosen with probability $\frac12$.
    
    Consequently, the conditional probabilities of the desired event in the two cases are
    \[
        \frac12\cdot\frac12\cdot 1\cdot 1\cdot\frac12
        =\frac18
    \]
    and
    \[
        \frac12\cdot\frac12\cdot 1\cdot\frac12\cdot\frac12
        =\frac1{16},
    \]
    respectively.

    Suppose instead that we require $6$ to be incomparable to $3$. In the first realisation of $\bF_5$, this placement is impossible. Indeed, nodes $1,2,3$ are pairwise incomparable, while
    \[
        5\prec 1,3,\qquad 5\parallel 2.
    \]
    The proposed placement of node $6$ would require
    \[
        6\prec 1,2,\qquad 6\parallel 3.
    \]
    This is precisely an instance of the non-amalgamation condition in Theorem~\ref{thm_TreeAmalgam}. 

    In the second realisation of $\bF_5$, however, both placements are possible, as illustrated in Figures~\ref{fig_6below12above4B} and~\ref{fig_6below12above4C}.
    
    Notice that the decision made when resolving node $3$ directly affects the subsequent resolution of node $4$. If $6\prec 3$, then $4\prec 6$ and $6\prec 4$ are both admissible and equally likely. If, instead, $6\parallel 3$, then $4\prec 6$ is forced.

    \begin{figure}[h!]
        \centering
        \begin{subfigure}[b]{0.32\textwidth}   
        \centering
            \begin{tikzpicture}[baseline={(current bounding box.center)}]
              \SetGraphUnit{1}
              \GraphInit[vstyle=Welsh]
              \renewcommand*{\VertexSmallMinSize}{1pt}
              \SetVertexMath
              \SetVertexLabel
              \tikzset{EdgeStyle/.style = {->,> = latex'}}

              \Vertex[x=-0.5,y=0,Lpos=90,L={1}]{1}
              \Vertex[x=1,y=0.5, Lpos=90,L={2}]{2}
              \Vertex[x=2.5,y=0, Lpos=90,L={3}]{3}
              \Vertex[x=1,y=-2,Lpos=-90,L={4}]{4}
              \Vertex[x=-1,y=-1, Lpos=180,L={5}]{5}
              \Vertex[x=2.5,y=-2, Lpos=-90,L={6}]{6}

              \Edge (4)(1)
              \Edge (4)(2)
              \Edge (4)(3)
              \Edge (5)(1)
              \Edge (6)(1)
              \Edge (6)(2)
              \Edge (6)(3)
              \Edge (4)(5)
              \Edge (5)(3)
              \Edge (4)(6)
              \Edge (6)(5)

              \tikzset{EdgeStyle/.style = {-,> = latex'}}
              \Edge[style={dashed}](5)(2)
              \Edges[style={dashed}](1,2,3,1)
        \end{tikzpicture} \caption{}\label{fig_6below12above4A}
        \end{subfigure}
        \begin{subfigure}[b]{0.32\textwidth}   
        \centering
            \begin{tikzpicture}[baseline={(current bounding box.center)}]
              \SetGraphUnit{1}
              \GraphInit[vstyle=Welsh]
              \renewcommand*{\VertexSmallMinSize}{1pt}
              \SetVertexMath
              \SetVertexLabel
              \tikzset{EdgeStyle/.style = {->,> = latex'}}

              \Vertex[x=-0.5,y=0,Lpos=90,L={1}]{1}
              \Vertex[x=1,y=0.5, Lpos=90,L={2}]{2}
              \Vertex[x=2.5,y=0, Lpos=90,L={3}]{3}
              \Vertex[x=1,y=-2,Lpos=-90,L={4}]{4}
              \Vertex[x=-1,y=-1, Lpos=180,L={5}]{5}
              \Vertex[x=2.5,y=-2, Lpos=-90,L={6}]{6}

              \Edge (4)(1)
              \Edge (4)(5)
              \Edge (4)(2)
              \Edge (4)(3)
              \Edge (5)(1)
              \Edge (6)(1)
              \Edge (4)(6)
              \Edge (6)(2)
              \Edge (6)(3)
              \Edge (6)(5)

              \tikzset{EdgeStyle/.style = {-,> = latex'}}
              \Edge[style={dashed}](5)(2)
              \Edge[style={dashed}](5)(3)
              \Edges[style={dashed}](1,2,3,1)
        \end{tikzpicture} \caption{}\label{fig_6below12above4B}
        \end{subfigure}
        \begin{subfigure}[b]{0.32\textwidth}   
        \centering
            \begin{tikzpicture}[baseline={(current bounding box.center)}]
              \SetGraphUnit{1}
              \GraphInit[vstyle=Welsh]
              \renewcommand*{\VertexSmallMinSize}{1pt}
              \SetVertexMath
              \SetVertexLabel
              \tikzset{EdgeStyle/.style = {->,> = latex'}}

              \Vertex[x=-0.5,y=0,Lpos=90,L={1}]{1}
              \Vertex[x=1,y=0.5, Lpos=90,L={2}]{2}
              \Vertex[x=2.5,y=0, Lpos=90,L={3}]{3}
              \Vertex[x=1,y=-2,Lpos=-90,L={4}]{4}
              \Vertex[x=-1,y=-1, Lpos=180,L={5}]{5}
              \Vertex[x=2.5,y=-2, Lpos=-90,L={6}]{6}

              \Edge (4)(1)
              \Edge (4)(5)
              \Edge (4)(2)
              \Edge (4)(3)
              \Edge (5)(1)
              \Edge (6)(1)
              \Edge (4)(6)
              \Edge (6)(2)
              \Edge (6)(5)

              \tikzset{EdgeStyle/.style = {-,> = latex'}}
              \Edge[style={dashed}](5)(2)
              \Edge[style={dashed}](5)(3)
              \Edge[style={dashed}](6)(3)
              \Edges[style={dashed}](1,2,3,1)
        \end{tikzpicture} \caption{}\label{fig_6below12above4C}
        \end{subfigure}
        
        \caption{Possible placements of node $6$ above $4$ and below both $1$ and $2$}
        \label{fig_4below6ex}
    \end{figure}
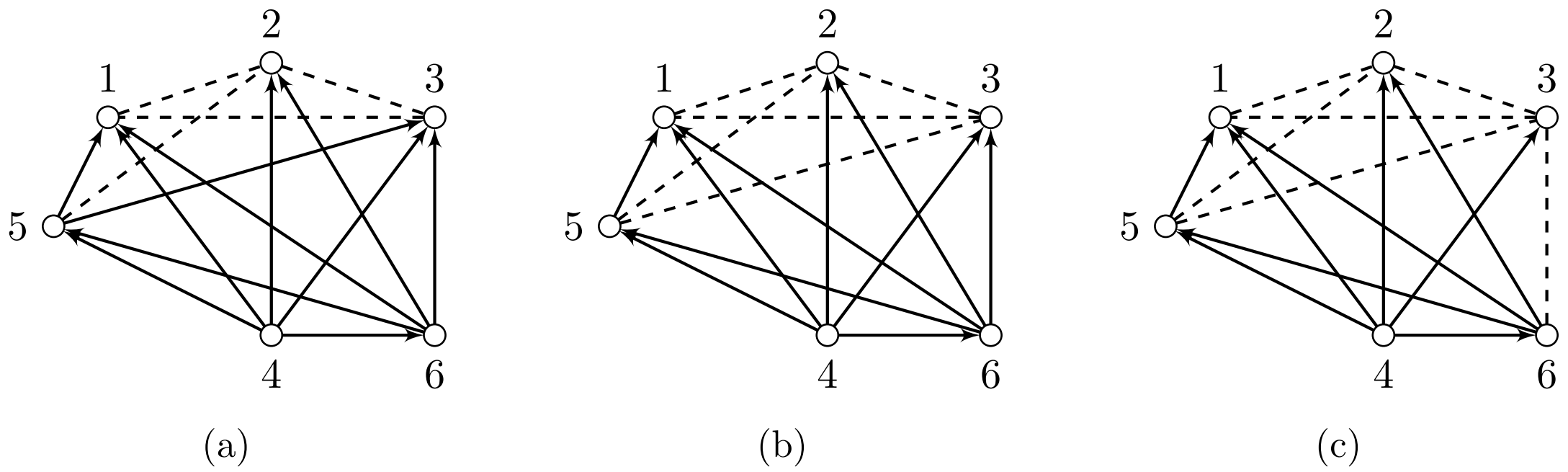

    Consequently, if we only require that $4\prec 6\prec 1,2$, the conditional probability of this event in the second
    realisation of $\bF_5$ is
    \[
        \frac12\cdot\frac12\cdot 1\cdot
        \left(\frac12\cdot\frac12+\frac12\cdot 1\right)
        =\frac3{16},
    \]
    whereas in the first realisation it is $\frac18$.

    Thus, the outcome of an earlier stage may affect both the probabilities of subsequent placements and the set of placements that are admissible.
\end{EX}

\textbf{AI declaration.} 
The authors used Claude Opus 5.5 (Anthropic) to assist with proofreading and to improve the clarity of exposition. The tool also helped identify an error in an earlier version of Theorem \ref{thm:main}. All mathematical ideas and results originate from the authors, who take full responsibility for the final version of the manuscript.

\bigskip

\textbf{Acknowledgements.} 
We acknowledge the support by DFG (German Research Foundation) under Germany’s Excellence Strategy EXC 2044–390685587, Mathematics M\"{u}nster: Dynamics–Geometry–Structure.
B. P. gratefully acknowledges the financial support of the Ministry of Science, Technological Development and Innovation of the Republic of Serbia (Grants No. 451-03-33/2026-03/ 200125 \& 451-03-34/2026-03/ 200125).

\bibliographystyle{abbrv}
\bibliography{RanTree}
\end{document}